\documentclass{amsart}

\usepackage[letterpaper,margin=1in]{geometry}
\usepackage[foot]{amsaddr}

\usepackage{amsmath,amssymb,amsthm}
\usepackage{hyperref}
\usepackage{mathtools}
\usepackage{enumerate}
\usepackage{bbm}
\usepackage{tikz}
\usepackage[normalem]{ulem} 
\usetikzlibrary{calc}

\newtheorem{introthm}{Theorem}

\newtheorem{theorem}{Theorem}[section]
\newtheorem{proposition}[theorem]{Proposition}
\newtheorem{lemma}[theorem]{Lemma}
\newtheorem{corollary}[theorem]{Corollary}

\theoremstyle{definition}
\newtheorem{definition}[theorem]{Definition}

\newtheorem{notation}[theorem]{Notation}

\theoremstyle{remark}
\newtheorem{remark}[theorem]{Remark}
\newtheorem{example}[theorem]{Example}

\numberwithin{equation}{section}

\newcommand{\R}{\mathbb{R}}
\newcommand\C{\mathbb{C}}
\newcommand\N{\mathbb{N}}

\newcommand\Z{\mathbb{Z}}
\newcommand{\T}{\operatorname{T}}

\newcommand{\<}{\langle}
\renewcommand{\>}{\rangle}

\DeclareMathOperator{\Tr}{Tr}

\DeclareMathOperator{\id}{id}
\DeclareMathOperator{\alg}{alg}

\DeclareMathOperator{\diag}{diag}
\DeclareMathOperator{\ad}{ad}

\DeclarePairedDelimiter{\ip}{\langle}{\rangle}

\DeclarePairedDelimiter{\norm}{\lVert}{\rVert}

\DeclarePairedDelimiter{\abs}{|}{|}
\DeclarePairedDelimiter{\set}{\{}{\}}

\newcommand{\cross}{\rotatebox[origin=c]{180}{\textnormal{\tiny\dag}}}

			\newcommand{\gp}{\mathop{\begin{tikzpicture}[baseline]
						\node[circle, fill=cyan, draw=black, inner sep=0pt, minimum size=3pt] (mid) at (0, 2.5pt) {};
						\foreach \x in {0,60,...,300} {
							\node[circle, fill=cyan, draw, inner sep=0pt, minimum size=3pt] (\x) at ($(mid)!6pt!(mid.\x)$) {};
							\draw (\x) -- (mid) ;
						}
			\end{tikzpicture}}}
			
			\def\semicolon{;}
			\def\applytolist#1{
				\expandafter\def\csname multi#1\endcsname##1{
					\def\multiack{##1}\ifx\multiack\semicolon
					\def\next{\relax}
					\else
					\csname #1\endcsname{##1}
					\def\next{\csname multi#1\endcsname}
					\fi
					\next}
				\csname multi#1\endcsname}

			\def\calc#1{\expandafter\def\csname c#1\endcsname{{\mathcal #1}}}
			\applytolist{calc}QWERTYUIOPLKJHGFDSAZXCVBNM;
			\def\bbc#1{\expandafter\def\csname b#1\endcsname{{\mathbb #1}}}
			\applytolist{bbc}QWERTYUIOPLKJHGFDSAZXCVBNM;
			\def\fc#1{\expandafter\def\csname f#1\endcsname{{\mathfrak #1}}}
			\applytolist{fc}QWERTYUIOPLKJHGFDSAZXCVBNM;
			\def\rc#1{\expandafter\def\csname r#1\endcsname{{\mathrm #1}}}
			\applytolist{rc}QWERTYUIOPLKJHGFDSAZXCVBNM;
			\def\ttc#1{\expandafter\def\csname t#1\endcsname{{\mathtt #1}}}
			\applytolist{ttc}QWERTYUIOPLKJHGFDSAZXCVBNM;
			
			\makeatletter
			\def\moverlay{\mathpalette\mov@rlay}
			\def\mov@rlay#1#2{\leavevmode\vtop{%
					\baselineskip\z@skip \lineskiplimit-\maxdimen
					\ialign{\hfil$#1##$\hfil\cr#2\crcr}}}
			\makeatother

			\title{The complete type decomposition of graph product von Neumann algebras}
			
			\date{}
			
			\author{Ian Charlesworth$^1$}
			\author{David Jekel$^2$}
			\author{Brent Nelson$^3$}
			
			\address{$^1$Adran Mathemateg, Prifysgol Caerdydd\hfill \url{charlesworthi@cf.ac.uk}}
			\address{$^2$Department of Mathematics and Statistics, University of Ottawa \hfill \url{djekel@uottawa.ca}}
			\address{$^3$Department of Mathematics, Michigan State University \hfill \url{brent@math.msu.edu}}
			
			\newcommand{\cmnt}[1]{\footnote{#1}}
			
\begin{document}
				
				\begin{abstract}
					We complete the type classification for arbitrary graph product von Neumann algebras, giving an analogue of Ueda's theorem on free products.  Our main result is that if $\cG$ is a finite, join-irreducible graph with at least three vertices and $(M,\varphi)$ is a graph product over $\cG$ of non-trivial von Neumann algebras $(M_v,\varphi_v)$ with faithful normal states, then $M$ is the direct sum of a diffuse full factor and a finite-dimensional part that was described explicitly by the previous work of the first two authors.  We determine the type of the diffuse part in terms of the the modular automorphism groups of $(M_v,\varphi_v)$.  This also yields a complete characterization of when the graph product over any finite graph is a factor and when it is a full factor.  For infinite join-irreducible graphs, we give a canonical decomposition into a non-amenable factor and an amenable part, but also provide examples where fullness of the non-amenable part can fail.
				\end{abstract}
				
				\maketitle
				
				\section{Introduction}
				
				Graph products of groups were introduced Green in her thesis \cite{Green1990}; given a graph $\mathcal{G}$ and groups $\Gamma_v$ indexed by the vertices, the graph product is the free product group generated by the $\Gamma_v$'s modulo the relations that $\Gamma_v$ and $\Gamma_w$ commute when $v \sim w$.
				Like many group constructions, graph products have counterparts in the setting of $\mathrm{C}^*$- and von Neumann algebras.
				These were studied by M{\l}otkowski \cite{Mlot2004} and Speicher and Wysocza{\'n}ski \cite{SpWy2016} from a noncommutative probability viewpoint, while many of their operator-algebraic properties were studied by Caspers and Fima \cite{CaFi2017}.
				Graph products have attracted a lot interest from operator algebraists over the last decade, as they
				generalize both tensor products and free products while balancing complexity and tractability (a few examples include \cite{AtkinsonHaagGraph,borstcasperssolid,CKL2021,COSY2026,graphproductsprimeness,DingKE2024PP,FKOP2026selfless,HorbezIoana2025}; see also the references in \cite[Introduction]{tesseract}).
				In particular, for a graph product $(M,\varphi) = \gp_{v \in \cG} (M_v,\varphi_v)$ of von Neumann algebras with faithful normal states, questions of type decomposition, factoriality, and fullness for graph products have already been answered in a variety of special cases:
				\begin{itemize}
					\item factoriality, fullness, and the atomic part of multiparameter Hecke algebras, or graph products of two-dimensional von Neumann hlgebras, were classified in \cite{Garncarek2016,RaumSkalski2023};
					\item factoriality and fullness were completely classified in the case where each $M_v$ contains a state-zero unitary in its centralizer $M_v^{\varphi_v}$ \cite{tesseract};
					\item the first two authors classified all the atomic summands in general graph product von Neumann algebras in \cite{CharJek2026}, leaving open the question of factoriality and fullness for the diffuse part.
				\end{itemize}
				In this paper, we resolve these questions for finite graphs in full generality and show that the behavior is analogous to that of free products exhibited in Ueda's theorem \cite[Theorem 4.1]{UedaTypeIIIfreeproduct}. We first remark that, similarly to \cite[Section 2.1]{tesseract}, it suffices to consider the case of a \emph{join-irreducible graph} $\cG=(\cV, \cE)$, that is, a graph that does not admit a decomposition of the form $\cV = \bigsqcup_{i \in \cI} \cV_i$ with $\abs{\cI} \geq 2$, each $\cV_i \neq \emptyset$, and each vertex in $\cV_i$ adjacent to each in $\cV_j$ when $i \neq j$ (for background on graph joins, see e.g. \cite{JoinDecomposition}). Indeed, for such a graph, the corresponding graph product von Neumann algebra decomposes as a tensor product of graph products over the subgraphs induced by the $\cV_i$
				\[
				\gp_{v \in \cG} (M_v,\varphi_v) = \overline{\bigotimes}_{i\in \cI} \gp_{v \in \cG_i} (M_v,\varphi_v),
				\]
				and the behavior of types, factoriality, and fullness under tensor products is well understood (though we caution the reader that type $\mathrm{III}_0$ algebras introduce some subtleties; for example, see \cite[Corollary 3.3.5]{ConnesTypeIIIclass}). We also note that a graph product over a join-irreducible graph with only two vertices is simply a free product, and so falls under the scope of Ueda's theorem.
				
				\begin{introthm} \label{introthm: factoriality}
					Let $\cG$ be a finite graph which is join-irreducible with $|\cV| \geq 3$.  Let $(M,\varphi)$ be the graph product over $\cG$ of non-trivial von Neumann algebras equipped with faithful normal states $(M_v,\varphi_v)$.
					\begin{enumerate}
						\item We have
						\[
						(M,\varphi) \cong (Q_0,\rho_0) \oplus (Q_1,\rho_1),
						\]
						where $(Q_0,\rho_0)$ is a diffuse full factor and $(Q_1,\rho_1)$ is finite-dimensional.
						\item The modular period group of $M$ is given by $\T(M)=\{t\in \R\colon \sigma_t^{\varphi_v}=\id \text{ for all } v\in \mathcal{V}\}$ and
						\[
						Q_0 \text{ is type }\begin{cases}
							\mathrm{II}_1 & \text{if each $\varphi_v$ is tracial for all $v\in \mathcal{V}$} \\
							\mathrm{III}_\lambda & \text{if each $\sigma^{\varphi_v}$ is periodic, with least common period $\frac{2\pi}{|\log(\lambda)|}$ for $\lambda \in (0,1)$} \\
							\mathrm{III}_1 & \text{otherwise}
						\end{cases}.
						\]
						\item The finite-dimensional factor summands appearing in $(Q_1,\rho_1)$ are classified by \cite[Theorem B]{CharJek2026}.
					\end{enumerate}
				\end{introthm}
				
				\noindent In particular, the theorem shows that, as in the case of free products, no type $\mathrm{I}_\infty$, $\mathrm{II}_\infty$, or $\mathrm{III}_0$ factors can appear in the graph product associated to a finite join-irreducible graph with $|\cV| \geq 3$, and the behavior of the modular automorphism group is very rigid.  We also emphasize that our results do not make any assumption on separability, and thus hold for all $\sigma$-finite von Neumann algebras.
				
				Our proof requires new techniques compared to Ueda's analysis of free products (although we invoke Ueda's results several times).  One of the main tools in Ueda's argument is the Dykema-style free compression trick \cite[Proposition 5.1]{Dykema1997freeproduct}, \cite[Lemma 2.2]{UedaTypeIIIfreeproduct}, which allows one to express a corner of a free product as another free product, and thus reduce many claims to the wholly diffuse case.  We were not able to find any straightforward analogue for graph products.  Instead, we examine the behavior of bimodules over a subalgebra underneath a certain corner, as we explain in more detail in the proof sketch below.
				
				Our second main result concerns what happens in the case of infinite graphs.
				If $\cG$ is infinite, then $M$ can be expressed as an inductive limit of $M_{\cG'}$ over finite induced subgraphs $\cG'$.
				Looking at some basic examples shows that the diffuse summand can fail to be full when $\cG$ is infinite, as we demonstrate in Section~\ref{sec: infinite graphs}.
				For instance, one can construct a join-irreducible graph so that every finite subset of vertices has a common neighbor, and this leads to a graph product which is an inductive limit of subalgebras with non-trivial commutants (see Proposition \ref{prop: infinite graph example}).
				Moreover, it can happen that the atomic parts associated to finite join-irreducible subgraphs produce in the inductive limit a non-trivial diffuse amenable summand, such as $L^\infty[0,1]$ or a hyperfinite $\mathrm{II}_1$ or type $\mathrm{III}_\lambda$ factor (see Example \ref{ex: diffuse amenable part}).
				
				However, there is still a canonical decomposition into a non-amenable factor (corresponding to the diffuse part in the case of finite graphs) and an amenable von Neumann algebra (corresponding to the atomic part in the case of finite graphs).
				
				\begin{introthm} \label{introthm: infinite case}
					Let $\cG$ be an infinite graph which is join-irreducible.  Let $(M,\varphi)$ be the graph product over $\cG$ of non-trivial von Neumann algebras equipped with faithful normal states $(M_v,\varphi_v)$. Then $M$ is the direct sum of a non-amenable factor $(Q_0,\rho_{0})$ and an amenable von Neumann algebra $(Q_1,\rho_1)$. Moreover, $(Q_0,\rho_0)$ still satisfies item (2) of Theorem \ref{introthm: factoriality}.
				\end{introthm}
				
				Let us briefly describe the proof strategy for proving factoriality in Theorem~\ref{introthm: factoriality}.(1). The idea is to take an element $z$ in the center and localize it to smaller and smaller subgraphs.
				More precisely, we fix a subset $\cV_0$ of one or two vertices such that the associated subalgebra $M_{\cV_0}$ has non-trivial diffuse summand and let $p$ be the projection onto this summand.
				We decompose $L^2(M)$ as an $M_{V_0}$-$M_{V_0}$-bimodule into coarse and trivial summands using the general bimodule decomposition for graph products from \cite{tesseract}.
				The join-irreducibility of the graph allows us to show that $pz$ must be contained $pM_{V'}p$ for some $V'$ strictly smaller than $\cV$ (see Section~\ref{subsec: bimodule argument}).
				Once we know that there is some vertex $w$ outside $V'$, we then can create multiple copies of that vertex without affecting $pz$.
				A free probabilistic averaging argument then forces $pz$ to live in $pM_{V' \cap S(w)}p$ where $S(w)$ is the set of vertices adjacent to $w$.
				We apply this strategy iteratively to push the center (under $p$) into smaller and smaller subgraphs until we finally reach $pM_{V_0}$ itself; this procedure exhausts the whole graph because any two vertices are connected by a path in the complementary graph.
				The concluding part of the argument uses Ueda's theorem on free products to study the behavior of subgraphs associated to two or three vertices with some amount of casework (see Section~\ref{subsec: averaging argument}).
				
				Once we have shown that $pMp$ is factor, we then need to show that the central support of $p$ recovers the entire diffuse part of $M$.  The idea is to show that, for any two non-adjacent vertices, the projection onto the diffuse part of the associated free product has the same central support $z$.  We then show that the images of $M_v$ in the summand $(1-z)M$ must be atomic and commute, leveraging the structure result for free products \cite{UedaTypeIIIfreeproduct} together with techniques from \cite{CharJek2026} (see Section~\ref{subsec: central support}).
				
				The classification of the modular period group $\T(M)$ is done by the same strategy as factoriality (in fact, simultaneously).
				The main point is that the framework of bimodule embeddings provides control over the normalizers of subalgebras just as well as their commutants; if the modular automorphism at time $t$ is inner, the associated unitary must normalize any subalgebra that admits a state-preserving expectation.
				(Compare this to Ueda's strategy in \cite[Proposition 3.1]{UedaTypeIIIfreeproduct}.)
				For the claim about fullness, we again follow a similar outline as for factoriality, but we must replace containment of bimodules with weak containment, and arrange that the base subalgebra $pM_{V_0}$ is a full factor (see Section~\ref{sec: fullness}).
				Fullness allows us to rule out the type $\mathrm{III}_0$ case by \cite[Theorem 6.18]{AndoHaag14}, and hence the type of $Q_0$ can be determined from the modular period group by \cite[Theorem 3.4.1]{ConnesTypeIIIclass}.
				For infinite graphs, we do not necessarily have fullness, but can still rule out the type $\mathrm{III}_0$ case after some additional argument (see proof of Theorem~\ref{introthm: infinite case} in Section~\ref{sec: proof of main}).
				
				The rest of the paper is organized as follows:
				\begin{itemize}
					\item Section~\ref{sec: preliminaries} recalls background on notation on von Neumann algebras and graph products;
					
					\item Section~\ref{sec: factoriality} proves the decomposition into a diffuse factor and a finite-dimensional/amenable part and the computation of the modular period group for Theorems~\ref{introthm: factoriality} and \ref{introthm: infinite case};
					
					\item Section~\ref{sec: fullness} proves that for a finite graph, the diffuse part is a full factor;
					
					\item Section~\ref{sec: proof of main} wraps up the proofs of Theorems~\ref{introthm: factoriality} and \ref{introthm: infinite case} and provides further corollaries; 
					
					\item Section~\ref{sec: infinite graphs} describes an infinite join-irreducible graph for which the non-amenable factor summand is often not full, and the amenable part can be diffuse.
				\end{itemize}

				\subsection*{AI Declaration}
				
				No large language models were used in the preparation of this article. It \emph{should} go without saying that as authors of the article we take full responsibility for its content, but we live in ``interesting'' times.  As only analog brains were used in the mathematical development, we cannot easily convey the precise prompts that led to these results, just that they were fueled by copious amounts of cookies.
				
				\subsection*{Funding}
				
				Brent Nelson was funded by NSF grant DMS-2554258.
				
				\section{Preliminaries}  \label{sec: preliminaries}
				
				\subsection{Von Neumann algebras and modular period group}
				
				Although we will assume familiarity with $\mathrm{C}^*$-algebras and von Neumann algebras, we recall here some important concepts and establish our conventions of notation.
				
				We consider \emph{$\sigma$-finite} von Neumann algebras; that is, von Neumann algebras admitting faithful normal statek.
				An \emph{inclusion} or \emph{embedding} $(M_1,\varphi_1) \hookrightarrow (M_2,\varphi_2)$ refers to a state-preserving (and hence normal and injective) $*$-homomomorphism.  An inclusion $\alpha: (M_1,\varphi_1) \to (M_2,\varphi_2)$ is said to be \emph{with expectation} if there is a state-preserving (and hence normal) conditional expectation from $M_2$ onto $\alpha(M_1)$.
				
				Given a pair $(M,\varphi)$ of a von Neumann algebra and a faithful normal state, we will denote by $L^2(M,\varphi)$ the associated GNS Hilbert space and we will usually identify $M$ with its representation on this space. The map $M\ni x\mapsto x^*$ viewed as a densely defined conjugate linear operator on $L^2(M,\varphi)$ is closable, and we denote its closure by $S_\varphi$.
				This map has polar decomposition $S_\varphi = J_\varphi \Delta_\varphi^{1/2}$ with $J_\varphi$ a conjugate linear isometric involution called the \emph{modular conjugation} of $\varphi$, and $\Delta_\varphi$ a positive self-adjoint non-singular operator called the \emph{modular operator} of $\varphi$.
				They satisfy
				\[
				J_\varphi M J_\varphi = M'\cap B(L^2(M,\varphi)) \qquad \text{ and } \qquad \Delta_\varphi^{it} M \Delta_\varphi^{-it}=M  \quad \forall t\in \R.
				\]
				The maps $\sigma_t^\varphi:=\ad_{\Delta_\varphi^{it}}\in \operatorname{Aut}(M)$, $t\in \R$, define a strongly continuous action $\sigma^\varphi\colon \R \curvearrowright M$ known as the \emph{modular automorphism group} of $\varphi$. The \emph{centralizer} of $\varphi$, denoted $M^\varphi$, is the fixed point subalgebra of this action, and it equivalently determined by
				\[
				M^\varphi = \{x\in M \colon \varphi(x y) = \varphi(yx)\ \forall y\in M\}
				\]
				(see \cite[Theorem VIII.2.6]{TakII}). 
				
				The \emph{continuous core} of $M$ is given by the crossed product $M\rtimes_{\sigma^\varphi} \R$ and it admits a dual action $\theta\colon \R\curvearrowright M\rtimes_{\sigma^\varphi} \R$  determined by
				\[
				\theta_t(x) = x \qquad \text{ and } \qquad \theta_t(\lambda_\varphi(s)) = e^{-ist} \lambda_\varphi(s) \quad x\in M,\ s,t\in \R.
				\]
				Thanks to Connes's cocycle derivative theorem (see \cite[Theorem VIII.3.3]{TakII}), the above is independent of $\varphi$ in the sense that if $\psi$ is another faithful normal state on $M$ then there is an isomorphism $M\rtimes_{\sigma^\varphi} \R \cong M\rtimes_{\sigma^\psi} \R$ that is the identity on the copies of $M$ and intertwines the dual actions.
				Therefore, the restriction of the dual action to the center of the continuous core $\cZ(M\rtimes_{\sigma^\varphi} \R)$ is an invariant of $M$, and it is called the \emph{flow of weights} on $M$.
				When $M$ is a type $\mathrm{III}$ factor, this restricted action is ergodic and determines the subtype of $M$ as follows: $M$ is type $\mathrm{III}_1$ if its flow of weights is trivial in the sense that $\cZ(M\rtimes_{\sigma^\varphi} \R)=\C$; $M$ is type $\mathrm{III}_\lambda$ for $0<\lambda <1$ if its flow of weights has period $|\log(\lambda)|$; and $M$ is type $\mathrm{III}_0$ if its flow of weights is aperiodic.
				If we declare the period $T$ of the flow of weights to be $0$ and $+\infty$ when $M$ is type $\mathrm{III}_1$ and type $\mathrm{III}_0$, respectively, then $T=|\log(\lambda)|$ holds for all $0\leq \lambda \leq 1$.
				The following lemmas are likely well-known, but finding no reference we provide the proofs for the convenience of the reader.
				
				\begin{lemma}\label{lemma: restricted flow of weights}
					Let $(N,\psi)\subseteq (M,\varphi)$ be an inclusion of type $\mathrm{III}$ factors with expectation. Suppose $N$ and $M$ are of type $\mathrm{III}_\nu$ and $\mathrm{III}_\mu$, respectively. If $(N^\psi)'\cap M \subset N$, then $\nu\leq \mu$. If $0<\nu,\mu<1$ then one more precisely has $\nu=\mu^n$ for some $n\in \N$.
				\end{lemma}
				
				\begin{proof}
					Let $E\colon M\to N$ be the faithful normal conditional expectation satisfying $\varphi = \psi\circ E$. Identify $M$ with its representation on $L^2(M,\varphi)$ so that we can identify $M\rtimes_{\sigma^{\varphi}} \R$ with its representation on $L^2(M,\varphi)\otimes L^2(\R)$. Note that $N^\psi \subseteq M\rtimes_{\sigma^{\varphi}} \R$ is then identified with $N^\psi\otimes \C$. Recall that $J_\varphi M J_\varphi\otimes \C$ is contained in the commutant of $M\rtimes_{\sigma^{\varphi}} \R$ (see \cite[Theorem X.1.21]{TakII}) and hence
					\[
					M\rtimes_{\sigma^{\varphi}} \R \subset (J_\varphi M J_\varphi\otimes \C)' = M \bar\otimes B(L^2(\R)).
					\]
					Similarly, $N\rtimes_{\sigma^{\psi}} \R \subset N\bar\otimes B(L^2(\R))$. Moreover, the map $E\otimes \id \colon M \bar\otimes B(L^2(\R)) \to N \bar\otimes B(L^2(\R))$ restricts to a conditional expectation $\tilde{E}\colon M\rtimes_{\sigma^{\varphi}} \R \to N\rtimes_{\sigma^{\psi}} \R $.
					
					Now, the assumption $(N^\psi)'\cap M \subset N$ implies
					\[
					\cZ(M \rtimes_{\sigma^{\varphi}} \R) \subset (N^\psi\otimes \C)'\ \cap M \bar\otimes B(L^2(\R)) \subset N \bar\otimes B(L^2(\R)).
					\]
					Consequently, 
					\[
					\cZ(M \rtimes_{\sigma^{\varphi}} \R) = (E\otimes \id)[\cZ(M \rtimes_{\sigma^{\varphi}} \R)] =\tilde{E}[\cZ(M \rtimes_{\sigma^{\varphi}} \R)] \subset N\rtimes_{\sigma^\psi} \R.
					\]
					It follows that
					\[
					\cZ(M \rtimes_{\sigma^{\varphi}} \R) \subseteq \cZ( N \rtimes_{\sigma^\psi} \R),
					\]
					and hence the flow of weights for $M$ is a restriction of that of $N$. This implies that the flow of weights for $M$ has a period less than or equal to that of the flow of weights for $N$; that is, $|\log(\mu)|\leq |\log(\nu)|$ and hence $\nu\leq \mu$ since both are at most one. If both periods are non-zero and finite (corresponding to $0<\nu,\mu < 1$), then we in fact obtain that $|\log(\nu)|=n|\log(\mu)|$ for some $n\in \N$ so that $\nu = \mu^n$.
				\end{proof}
				
				\begin{lemma}\label{lemma: generated by III_1 subfactors}
					Let $(M,\varphi)$ be a factor equipped with a faithful normal state. Suppose $M$ is generated by an increasing net $(M_i)_{i\in I}$ of type $\mathrm{III}_1$ subfactors each admitting a $\varphi$-preserving conditional expectation from $M$. Then $M$ is type $\mathrm{III}_1$.
				\end{lemma}
				\begin{proof}
					For each $i\in I$, the $\varphi$-preserving conditional expectation from $M$ onto $M_i$ lifts to a faithful normal conditional expectation
					\[
					E_i\colon M\rtimes_{\sigma^\varphi} \R \to M_i \rtimes_{\sigma^\varphi} \R.
					\]
					Noting the the continuous cores of the $M_i$ form an increasing net that generates the continuous core of $M$, it follows that $E_i(x) \to x$ in the weak operator topology for all $x\in M\rtimes_{\sigma^\varphi} \R$. For $z\in \cZ(M\rtimes_{\sigma^\varphi} \R)$, we have $E_i(z)\in \cZ(M_i\rtimes_{\sigma^\varphi} \R) = \C$ since $M_i$ is a  type $\mathrm{III}_1$ factor, and thus $z\in \C$ as a weak operator topology limit of scalars. Therefore $M\rtimes_{\sigma^\varphi} \R$ is a factor and consequently $M$ is type $\mathrm{III}_1$.
				\end{proof}

				Another implication of Connes's cocycle derivative theorem is that all modular automorphism groups on a given von Neumann algebra are at each $t\in \R$ simultaneously inner or outer. Thus the \emph{modular period group} of a von Neumann algebra $M$ equipped with a faithful normal state $\varphi$ is defined to be
				\[
				\T(M) = \{t\in \R\colon \exists u\in M\ \sigma_t^\varphi=\ad_u\}.
				\]
				When $M$ is a factor, the modular period group can be used to distinguish between types as follows: if $M$ is semifinite then $\T(M)=\R$; if $M$ is type $\mathrm{III}_\lambda$ for $0<\lambda <1$ then $\T(M)=\frac{2\pi}{|\log(\lambda)|} \Z$; and if $M$ is type $\mathrm{III}_1$ then $\T(M)=\{0\}$.
				However, type $\mathrm{III}_0$ factors can have any of these modular period groups (see \cite[Corollary 3.3.5 and Theorem 3.4.4]{ConnesTypeIIIclass}), and so this invariant alone does determine the type of a factor.
				Fortunately, this will not present an issue for us in the context of Theorem~\ref{introthm: factoriality} since fullness will rule out the type $\mathrm{III}_0$ case (see \cite[Theorem 6.18]{AndoHaag14}).
				
				\begin{remark} \label{rem: T set}
					We have the following facts:
					\begin{enumerate}
						\item If $M$ is a semifinite von Neumann algebra (not necessarily a factor), then $\T(M) = \R$ since all modular automorphisms are inner (see \cite[Theorem VIII.3.14]{TakII}).
						\item If $M = M_1 \oplus M_2$, then $\T(M) = \T(M_1) \cap \T(M_2)$ (which is straightforward to verify).
					\end{enumerate}
					In particular, if $M= M_1 \oplus M_2$ with $M_2$ semifinite, then $\T(M)=\T(M_1)$.
				\end{remark}

				\begin{lemma} \label{lem: T set of corner}
					Let $(M,\varphi)$ be a factor with faithful normal state.  Let $p$ be a projection in the centralizer of $\varphi$, and let $\psi$ be the state on $pMp$ given by $\psi(pxp) = \varphi(pxp) / \varphi(p)$. Then $\sigma_t^\psi =\sigma_t^\varphi|_{pMp}$, and for each $t\in \R$ one has that $\sigma_t^\varphi$ is inner if and only if $\sigma_t^\psi$ is inner.
				\end{lemma}
				
				\begin{proof}
					The first statement follows from the fact that the modular automorphism group is uniquely characterized by preserving the state and satisfying the KMS boundary condition (see \cite[Theorem VIII.1.2]{TakII}).
					
					Now, suppose that $\sigma_t^\varphi = \ad_u$.  Since $\sigma_t^\varphi(p) = p$, we have $upu^* = p$ or $up = pu$.  Thus, $pu$ is a unitary in $pMp$ and $\sigma_t^\psi(pxp) = \sigma_t^\varphi(pxp) = upxpu^* = (pu)(pxp)(pu)^*$, so that $\sigma_t^\psi = \ad_{pu}$.
					
					Conversely, suppose that $\sigma_t^\psi = \ad_w$ for some unitary $w \in pMp$.  View $w$ as a partial isometry in $M$.  Fix partial isometries $(v_j)_{j \in \N}$ such that
					\[
					\sum_j v_jv_j^* = 1, \qquad v_j^*v_j \leq p,
					\]
					where the summation is of pairwise orthogonal projections and converges in the strong operator topology.  Let
					\[
					u = \sum_j \sigma_t^\varphi(v_j) w v_j^*.
					\]
					Note that
					\[
					u^*u = \sum_{j,k} v_j w^* \sigma_t^\varphi(v_j^*) \sigma_t^\varphi(v_k) w v_k^* = \sum_{j,k} v_j w^* \sigma_t^\varphi(v_j^* v_k) w v_k^* = \sum_{j,k} v_j v_j^* v_k v_k^* = 1,
					\]
					where we have used the fact that $v_j^*v_k \in pMp$ and hence also $\sigma_t^\varphi(v_j^*v_k) \in pMp$ since $\sigma_t^\varphi(p) = p$. Likewise,
					\[
					uu^* = \sum_{j,k} \sigma_t^\varphi(v_j) w v_j^* v_k w^* \sigma_t^\varphi(v_k^*) = \sum_{j,k} \sigma_t^\varphi(v_j) \sigma_t^\varphi(v_j^*v_k) \sigma_t^\varphi(v_k^*) = \sum_{j,k} \sigma_t^\varphi(v_jv_j^* v_kv_k^*) = 1.
					\]
					Thus, $u$ is unitary.  Similar computations show that for $x \in M$,
					\[
					\sigma_t^\varphi(x) = \sum_{j,k} \sigma_t^\varphi(v_j v_j^* x v_k v_k^*) = \sum_{j,k} \sigma_j(v_j) \sigma_t^\varphi(v_j^*xv_k) \sigma_t^\varphi(v_k^*) = \sum_{j,k} \sigma_j(v_j) w v_j^*xv_k w^* \sigma_k(v_k^*) = uxu^*,
					\]
					using that $v_j^*xv_k \in pMp$.
				\end{proof}
				
				\subsection{Bimodules over von Neumann algebras}
				
				In the von Neumann algebra setting, an \emph{$M$-$N$-bimodule} is a Hilbert space $\mathcal{H}$ equipped with normal left action of $M$ and a normal right action of $N$.  Given a von Neumann algebra with faithful normal state $(M,\varphi)$, recall that $L^2(M,\varphi)$ is an $M$-$M$-bimodule with actions
				\[
				x\cdot \xi \cdot y= x(J_\varphi y^* J_\varphi) \xi,
				\]
				where $J_\varphi$ is the modular conjugation operator.  Similarly, if $N$ is a von Neumann subalgebra of $M$, then $L^2(M,\varphi)$ can be viewed as an $N$-$N$-bimodule.
				
				We will need to consider the Connes fusion of bimodules over $\sigma$-finite von Neumann algebras (see Theorem~\ref{thm: bimodule decomposition for graph products 2} below).
				We refer the reader to \cite[Section 2]{OOTHaag} for general details, but for our purposes it suffices to consider the following special case. Let $(M,\varphi)$ and $(N,\psi)$ be von Neumann algebras with faithful normal states, and let $B\subset M$ be a von Neumann subalgebra admitting a $\varphi$-preserving conditional expectation $E_B\colon M\to B$. If $\cH$ is a $B$-$N$-bimodule, then the $M$-$N$-bimodule
				\[
				L^2(M,\varphi)\underset{B}{\otimes} \cH
				\]
				is formed by separation and completion of the algebraic tensor product $\widehat{M}\odot \cH$ with respect to
				\[
				\langle \hat{x}\otimes \xi, \hat{y}\otimes \eta\rangle := \langle E_B(y^*x)\cdot \xi, \eta\rangle.
				\]
				We will denote the equivalence class of $\hat{x}\otimes \xi$ by $\hat{x}\otimes_B \xi$. We also note that as $B$-$B$-bimodules
				\[
				L^2(M,\varphi)\otimes_B L^2(B,\varphi|_B) \cong L^2(B,\varphi|_B)\otimes_B L^2(M,\varphi)\cong L^2(M,\varphi).
				\]
				That is, $L^2(B,\varphi|_B)$ is an identity element with respect to the operation $\otimes_B$.
				\cmnt{TODO: check back later; is it better to swap roles of B and N so that $N \subseteq M$ as elsewhere in the paper?}
				
				We will also use the notion of anti-coarse space from \cite{HJKENS2027}.
				Let $(M,\varphi)$ be a von Neumann algebra with faithful normal state, and let $N$ be a von Neumann subalgebra with a $\varphi$-preserving expectation.
				Then the anti-coarse space for the inclusion $N\subseteq M$ is defined as the $N$-$N$-submodule of $L^2(M,\varphi)$ given by:
				\[
				L_{\cross}^2(N \subseteq M) :=\bigcap \{\ker(T)\colon T\in \text{Hom}_{N-N}(L^2(M,\varphi), L^2(N,\varphi|_N)\otimes L^2(N,\varphi|_N)\}
				\]
				Up to an $N$-$N$-bimodule isomorphism, this space depends on $\varphi$ only insofar as it requires the existence of a $\varphi$-preserving expectation (see the first bullet point following the proof of \cite[Proposition 4.2]{HJKENS2027}), and so we suppress $\varphi$ in the notation.  We also recall that the von Neumann algebra generated by the normalizer
				\[
				\mathcal{N}_M(N) := \{u \in \mathcal{U}(M): uNu^* = N\}
				\]
				is contained in the anti-coarse space when $N$ is diffuse by \cite[Proposition 4.4]{HJKENS2027}.
				
				\subsection{Ueda's theorem on free products}
				
				Theorem~\ref{introthm: factoriality} can be viewed as a generalization of Ueda's theorem on the structure of free product von Neumann algebras (see \cite[Theorem 4.1]{UedaTypeIIIfreeproduct}).
				While the overall strategy of proof is quite different, we still frequently rely on Ueda's result and so we recall it here for the convenience of the reader.
				
				\begin{theorem}[Ueda's free product theorem {\cite[Theorem 4.1]{UedaTypeIIIfreeproduct}}] \label{thm: Ueda}
					Consider a free product of non-trivial von Neumann algebras equipped with faithful normal states:
					\[
					(M,\varphi)= (M_1, \varphi_1) * (M_2,\varphi_2).
					\]
					If $p\in M$ is the central projection onto the diffuse summand of $M$, then $(1-p) M$ is always finite dimensional (and possibly zero), and $p M$ is a factor if and only if $\dim(M_1)+\dim(M_2)\geq 5$.
					In this case, $p M$ is a full factor of type $\mathrm{II}_1$ or $\mathrm{III}_\lambda$ with $0<\lambda \leq 1$ and one has $\T(M)=\{t\in \R \colon \sigma_t^{\varphi_1} = \operatorname{id}= \sigma_t^{\varphi_2}\}$.
				\end{theorem}
				
				\begin{remark} \label{rem: free product discrete projections}
					The precise formula for the atomic summand in the previous theorem is given in \cite[Theorem 4.1]{UedaTypeIIIfreeproduct}, and while we will not need it in its entirety we will require a few easily observed consequences.
					\begin{enumerate}
						\item Any atomic factor summand $p M$ of $M$ is of the form $\bM_n\otimes \bM_{n'}$  with $\min(n,n')=1$, where $\bM_n$ and $\bM_{n'}$ occur as atomic summands $q_1 M_1$ and $q_2 M_2$, respectively, such that $p M_1 = p q_1 M_1 = \bM_n\otimes 1$, $p M_2 = p q_2 M_2 = 1\otimes \bM_{n'}$, and $(1-p)q_1 \neq 0 \neq (1-p)q_2$.
						\item If we fix a minimal central projection $q_1$ in $M_1$, and let $p_1$, \dots, $p_k$ be the minimal central projections in $M$ with $p_j \leq q$, then $\sum_{j=1}^k \varphi(p_j) < \varphi(q)$.
						\item The images of $M_1$ and $M_2$ under the entire atomic part of $M$ commute.  This can be seen from (1) since for each minimal central projection $p$ in the atomic part of $M$, the images of $M_1$ and $M_2$ in $pM$ commute.
					\end{enumerate}
				\end{remark}
				
				\subsection{Graphs and graph products}
				
				We will always assume graphs are simple, i.e., undirected, without multi-edges, and without self-loops.
				The vertex and edge sets are allowed to be infinite.
				We write $v \sim w$ for $(v,w) \in \mathcal{E}$ and we define $S(v)=\{w\in \cV\colon v\sim w\}$.
				
				Given a graph $\cG = (\cV, \cE)$, denote by $\cV^*$ the set of words with letters drawn from the vertex set $\cV$, i.e., the set of finite sequences of elements of $\cV$.
				For a word $w = w_1 \cdots w_\ell$, an \emph{admissible swap} is a transposition of adjacent indices $\sigma = (i\ i+1) \in \cS_n$ with $w_i$ adjacent to $w_{i+1}$ in $\cG$; the word $\sigma\cdot w = w_1 \cdots w_{i-1}w_{i+1}w_iw_{i+2}\cdots w_\ell$ is obtained from $w$ via this swap.
				Words $w$ and $w'$ are said to be \emph{equivalent} if one can be obtained from the other via zero or more admissible swaps.
				An equivalence class of words is said to be \emph{reduced} (or \emph{$\cG$-reduced}) if it does not contain any word with consecutive copies of the same letter; a word is reduced if its equivalence class is. We will denote by $\cV^{\cG}$ the set of equivalence classes of words, and by $\cV^{\cG}_{\mathrm{red}}$ the set of reduced equivalence classes.

				For a graph $\cG = (\cV, \cE)$, the graph product of von Neumann algebras is defined spatially, and so we must first define the graph product of pointed Hilbert spaces.
				Now suppose that $(\cH_v, \xi_v)_{v \in \cV}$ are Hilbert spaces with specified unit vectors $\xi_v \in \cH_v$ indexed by the vertex set of $\cG$, and denote by $\mathring\cH_v$ the subspace $\xi_v^\perp$.
				Given a reduced word $w = w_1\cdots w_\ell \in \cV^*$, let
				\[
				\mathring\cH_{w} = \mathring\cH_{w_1} \otimes \cdots \otimes \mathring\cH_{w_\ell}.
				\]
				For an admissible swap on $w$ yielding $w'$ we have an induced unitary $\mathring\cH_w \to \mathring\cH_{w'}$ given by swapping the corresponding tensor factors; let us denote by $\mathring\cH_{[w]}$ the quotient of $\bigoplus_{w' \in [w]} \mathring\cH_{w'}$ which identifies vectors corresponding to such swaps.
				
				We now define the graph the graph product Hilbert space
				\[\mathring\cH= \bigoplus_{[w] \in \cV^\cG_{\mathrm{red}}} \mathring\cH_{[w]}\]
				with state vector given by a choice of unit vector $\xi \in \mathring\cH_{[]} \cong \bC$ (the space corresponding to the empty word).
				
				Fix $v \in \cV$. Given $[w] \in \cV^{\cG}_{\mathrm{red}}$, either $[vw] \in \cV^{\cG}_{\mathrm{red}}$ or there is a unique $[w'] \in \cV^{\cG}_{\mathrm{red}}$ so that $[w] = [vw']$.
				Hence we can write
				\[\cH \cong \bigoplus_{\substack{[w] \in \cV^{\cG}_{\mathrm{red}} \\ [vw]\text{ reduced}}} (\mathring\cH_{[w]} \oplus \mathring\cH_{[vw]}) \cong (\bC \oplus \mathring\cH_{v}) \otimes \bigoplus_{\substack{[w] \in \cV^{\cG}_{\mathrm{red}} \\ [vw]\text{ reduced}}} \mathring\cH_{[w]}\cong \cH_v \otimes \bigoplus_{\substack{[w] \in \cV^{\cG}_{\mathrm{red}} \\ [vw]\text{ reduced}}} \mathring\cH_{[w]}\]
				by identifying $(\eta + \zeta_v)\otimes \zeta \in \mathring\cH_{[w]} \oplus \mathring\cH_{[vw]}$ on the left hand side with $\xi_v \otimes \eta + \zeta_v\otimes \zeta$ on the right.
				Letting $U_v$ be the unitary implementing the above isomorphism, we have a representation of $B(\cH_v)$ on $\cH$ by $T \mapsto U_v^*(T\otimes 1)U_v$.
				
				Given von Neumann algebras with faithful normal states $(M_v, \varphi_v)$ for each $v \in \cV$, we define their graph product $\gp_{v \in \cG} (M_v, \varphi_v)$ as follows.
				For each $v$, take the pointed Hilbert space $(L^2(M_v, \varphi_v), \hat1)$, and let $\cH$ be the corresponding graph product of pointed Hilbert spaces.
				Then $\gp_{v \in \cG} (M_v, \varphi_v)$ is the von Neumann subalgebra of $B(\cH)$ generated by the algebras $U_v^*(M_v \otimes 1)U_v$ with vector state given by $\xi$, the designated state vector in $\cH$.
				
				Given a graph product $(M, \varphi) = \gp_{v \in \cG} (M_v, \varphi_v)$ and a subset $\cV' \subseteq \cV$, we will denote by $M_{\cV'}$ the von Neumann subalgebra of $M$ generated by $(M_v)_{v \in \cV'}$; we have $M_{\cV'} = \gp_{v\in \cG'} (M_v, \varphi_v)$ where $\cG'$ is the subgraph of $\cG$ induced by $\cV'$.
				
				Based on the structure of the Hilbert space and certain word decompositions, the present authors together with de Santiago, Hayes, and Kunnawalkam Elayavalli, proved the following general bimodule decomposition theorem for the graph product with respect to subalgebras associated to induced subgraphs.  We remark that although the graphs in that paper were generally assumed to be finite, the proof of this theorem in \cite[Section 5]{tesseract} works verbatim without the finiteness assumption.
				
				\begin{theorem}[{\cite[Main Theorem 0.4]{tesseract}}] \label{thm: bimodule decomposition for graph products}
					Let $\cG=(\cV,\cE)$ be a graph, let $\{(M_v,\varphi_v)\colon v\in \cV\}$ be a family of von Neumann algebras with faithful normal states, and let $(M,\varphi) = \gp_{v \in \cG} (M_v,\varphi_v)$. For $\cV_1, \cV_2 \subseteq \cV$ one has
					\begin{equation} \label{eq: bimodule multiplicity}
						_{M_{\cV_1}} L^2(M,\varphi)_{M_{\cV_2}} \cong \bigoplus_{U \subseteq \cV_1 \cap \cV_2} (_{M_{\cV_1}} L^2(M_{\cV_1},\varphi_{\cV_1}) \underset{M_U}{\otimes} L^2(M_{\cV_2},\varphi_{\cV_2})_{M_{\cV_2}})^{\oplus k_{\cG}(\cV_1,\cV_2,U)}
					\end{equation}
					where the $k_{\cG}(\cV_1,\cV_2,U)$'s are certain constants in $\N_0 \cup \{\infty\}$ determined by the structure of the graph and the dimensions of the $M_v$s.
				\end{theorem}
				
				In fact, we will use the following form of the theorem, which specializes to the case where $\cV_1 = \cV_2$ and separates out the summands corresponding to a certain subalgebra.
				
				\begin{theorem} \label{thm: bimodule decomposition for graph products 2}
					Let $\cG=(\cV,\cE)$ be a graph, let $\{(M_v,\varphi_v)\colon v\in \cV\}$ be a family of von Neumann algebras with faithful normal states, and let $(M,\varphi) = \gp_{v \in \cG} (M_v,\varphi_v)$.  Let $\cV_0 \subseteq \cV$, and let
					\[
					\cV_0' = \{v' \in \cV: v' \sim v \text{ for all } v \in \cV_0\}.
					\]
					Then as bimodules over $M_{\cV_0}$,
					\[
					_{M_{\cV_0}}[L^2(M,\varphi) \ominus L^2(M_{\cV_0 \cup \cV_0'},\varphi_{\cV_0 \cup \cV_0'})]_{M_{\cV_0}} \cong \bigoplus_{U \subsetneq \cV_0} (_{M_{\cV_1}} L^2(M_{\cV_0},\varphi_{\cV_0}) \underset{M_U}{\otimes} L^2(M_{\cV_0},\varphi_{\cV_0})_{M_{\cV_0}})^{\oplus r_U}
					\]
					for some $r_U \in \N_0 \cup \{\infty\}$.
				\end{theorem}
				
				To see why this result follows from \cite[Section 5]{tesseract}, take $\cV_1 = \cV_2 = \cV_0$ in Theorem~\ref{thm: bimodule decomposition for graph products} and recall from \cite[Proof of Theorem 5.4]{tesseract} that the summands in \eqref{eq: bimodule multiplicity} arise as cyclic bimodules generated by products $\xi = \xi_1 \dots \xi_n$ of state-zero elements $\xi_j \in M_{v_j}$ where $v_1 \dots v_n$ is a word such that $v v_1 \dots v_n$ and $v_1 \dots v_n v$ are reduced for every $v \in \cV_0$.  In \cite[Lemma 5.3]{tesseract}, the cyclic bimodule $\overline{M_{\cV_0} \xi M_{\cV_0}}$ is shown to be isomorphic to $L^2(M_{\cV_0},\varphi_{\cV_0}) \otimes_{M_U} L^2(M_{\cV_0},\varphi_{\cV_0})$ where
				\[
				U = \{v \in \cV_0: v \sim v_1, \dots, v \sim v_n\}.
				\]
				In particular, the case where $U = \cV_0$ arises precisely when $v_1 \dots v_n$ are adjacent to all the vertices in $\cV_0$, or in other words, $v_1$, \dots, $v_n \in \cV_0'$, which also implies that $\xi \in L^2(M_{\cV_0'},\varphi_{\cV_0'})$.  Since $M_{\cV_0}$ and $M_{\cV_0'}$ are in tensor position, the $M_{\cV_0}$-$M_{\cV_0}$-submodule of $L^2(M,\varphi)$ generated by these $L^2(M_{\cV_0'},\varphi_{\cV_0'})$ is precisely $L^2(M_{\cV_0 \cup \cV_0'})$.  Hence, the complementary part $L^2(M,\varphi) \ominus L^2(M_{\cV_0 \cup \cV_0'})$ consists of the summands in \eqref{eq: bimodule multiplicity} where $U \subsetneq \cV_0$.
				
				\subsection{Conditional expectations for inclusions of summands}
				
				The following lemmas deal with the relationship between direct summands and inclusions/conditional expectations of von Neumann algebras with faithful normal states.  They are a refinement of the techniques from \cite[Section 3.3]{CharJek2026}, and will be used in Section~\ref{subsec: central support} to establish the decomposition into a diffuse factor and a finite-dimensional summand.
				
				\begin{notation}
					\label{not: Lambda}
					Let $\alpha : (M_1,\varphi_1) \hookrightarrow (M_2,\varphi_2)$ be an inclusion with expectation. Let $(N_2,\psi_2)$ be a direct summand of $(M_2,\varphi_2)$, and let $\pi_2: M_2 \to N_2$ be the projection map.  Since $\pi_2 \circ \alpha$ is a normal $*$-homomorphism, $\ker(\pi_2 \circ \alpha)$ is a weakly closed two-sided ideal of $M_1$, and hence it is a direct summand.  The complementary direct summand $(N_1,\psi_1)$ in $(M_1,\varphi_1)$ will be denoted by $\Lambda_\alpha[(N_2,\psi_2)] = (N_1,\psi_1)$.
				\end{notation}
				
				\begin{lemma} \label{lem: inclusion of corners}
					Let $\alpha: (M_1,\varphi_1) \to (M_2,\varphi_2)$ be an inclusion with expectation, let $(N_2,\psi_2)$ be a direct summand of $(M_2,\varphi_2)$, and let $(N_1,\psi_1) = \Lambda_\alpha[(N_2,\psi_2)]$.
					\begin{enumerate}
						\item Let $\pi_2: M_2 \to N_2$ be the canonical projection.  Then $\pi_2 \circ \alpha|_{N_1}$ is an injective unital normal $*$-homomorphism $N_1 \to N_2$.
						\item Letting $\alpha^*: M_2 \to M_1$ be the conditional expectation associated to $\alpha$, there exists a unique $y \in \cZ(N_1)$ and normal unital completely positive map $\varepsilon: N_2 \to N_1$ such that
						\[
						\alpha^*(x) = y \varepsilon(x) \text{ for } x \in N_2.
						\]
						\item This $y$ has support projection in $M_1$ equal to $1_{N_1}$.
						\item $\varepsilon$ provides a faithful conditional expectation $N_2 \to N_1$ compatible with the inclusion $\beta = \pi_2 \circ \alpha|_{N_1}$.
						\item There is an isometric $N_2$-bimodule isomorphism
						\[
						1_{N_2} L^2(M_2) \otimes_{\alpha(M_1)} L^2(M_2) 1_{N_2} \cong L^2(N_2) \otimes_{\beta(N_1)} L^2(N_2)
						\]
						given on simple tensors by $a \otimes b \mapsto a \beta(y)^{1/2} \otimes b$ for $a, b \in N_2$.
					\end{enumerate}\cmnt{elsewhere we've used $E$ for an expectation, or $E_{M_1}$; here we use $\epsilon$ and $\alpha^*$; do we want to be consistent?}
				\end{lemma}
				
				\begin{proof}
					(1) It is clear that $\pi_2 \circ \alpha|_{N_2}$ is a normal $*$-homomorphism.  By definition of $N_1$, we have that $1 - 1_{N_1}$ is in the kernel of $\pi_2 \circ \alpha$, which implies that $\pi_2 \circ \alpha|_{N_2}$ is unital.  Moreover, since we defined $N_1$ as the summand of $M_1$ complementary to the kernel of $\pi_2 \circ \alpha$, we have that $\ker(\pi_2 \circ \alpha) \cap N_1 = 0$, meaning that $\pi_2 \circ \alpha|_{N_1}$ is injective.
					
					(2)-(3) First, we show existence of $y$ and $\varepsilon$.  Let $y = \alpha^*(1_{N_2}) \in M_1$.  Using the bimodule property of the conditional expectation $\alpha^*$, we see that $y \in \cZ(M_1)$.  For $x \in M_1$, we have
					\[
					\alpha^*[\pi_2 \circ \alpha(x)] = \alpha^*[\alpha(x) 1_{N_2}] = x \alpha^*[1_{N_2}] = xy = yx.
					\]
					Applying this to $x = 1 - 1_{N_1}$, we see that $(1 - 1_{N_1}) y = 0$.  Thus, letting $p$ be the range projection of $y$, we have $p \leq 1_{N_1}$.  Applying the above identity again to $x = 1_{N_1} - p$, we see that $\pi_2 \circ \alpha(1_{N_1} - p) = 0$ and by injectivity of $\pi_2 \circ \alpha|_{N_1}$, we have $1_{N_1} - p = 0$.  Thus, the support projection of $y$ is equal to $1_{N_1}$, which establishes claim (3).
					
					For $k \in \bN$, let $p_k= \mathbf{1}_{(1/(k+1),1/k]}(y)$ be the spectral projection of $y$ associated to $(1/(k+1),1/k]$.  Since $y \leq 1$ and its support projection is $1_{N_1}$, we have $\sum_{k \in \bN} p_k = 1_{N_1}$.  Moreover, there is a unique positive element $z_k \in \cZ(N_1)$ with $z_k y = p_k$. Let $\varepsilon_k: N_2 \to N_1$ be given by $\varepsilon_k[x] = z_k \alpha^*(x)$.  This is a unital, normal, completely positive map from $N_2$ to $p_k N_1$.  Since $N_1 \cong \bigoplus_k p_k N_1$, the map $\varepsilon: N_2 \to N_1$ given by $\varepsilon(x) = \sum_k \varepsilon_k(x)$ is unital, normal, and completely positive.  Moreover, for $x \in N_2$, we have
					\[
					y \varepsilon(x) = \sum_k yz_k \alpha^*(x) = \sum_k p_k \alpha^*(x) = \alpha^*(x).
					\]
					
					Thus, the existence of $y$ and $\varepsilon$ has been established.  The uniqueness of $y$ is immediate since $y = y \cdot 1_{N_1} = y \varepsilon(1_{N_2}) = \alpha^*(1_{N_2})$.  To show uniqueness of $\varepsilon$, note that if we have two candidates $\varepsilon$ and $\varepsilon'$, then $y \varepsilon(x) = y \varepsilon'(x)$ for all $x \in N_2$.  Since the support projection of $y$ is $1_{N_1}$, we conclude that $\varepsilon(x) = \varepsilon'(x)$.
					
					(4) For $x \in N_1$, we have
					\begin{align*}
						y \varepsilon \circ \pi_2 \circ \alpha(x) &= \alpha^* \circ \pi_2 \circ \alpha(x) \\
						&= \alpha^*[1_N \cdot \alpha(x)] = \alpha^*[1_N] x = yx.
					\end{align*}
					Since the support projection of $y$ is $1_{N_1}$, we conclude that $\varepsilon \circ \pi_2 \circ \alpha(x) = x$.  Thus, $\varepsilon$ gives a conditional expectation compatible with the inclusion $\pi_2 \circ \alpha|_{N_1}$.  It remains to show faithfulness.  Suppose that $x \in N_2$ with $\varepsilon(x^*x) = 0$.  Then by construction,
					\[
					0 = y \varepsilon(x^*x) = \alpha^*(x^* x).
					\]
					By faithfulness of the conditional expectation $\alpha^*$, we conclude that $x = 0$.
					
					(5) For $a_1, a_2, b_1, b_2 \in N_2$, we have
					\begin{align*}
						\ip{a_1 \otimes b_1, a_2 \otimes b_2}_{L^2(M_2) \otimes_{\alpha(M_1)} L^2(M_2)} &= \varphi( b_1^* \alpha(\alpha^*(a_1^*a_2)) b_2 ) \\
						&= \psi_2( b_1^* \beta(y \varepsilon(a_1^*a_2)) b_2) \\
						&= \psi_2( b_1^* \beta( y^{1/2} \varepsilon(a_1^*a_2) y^{1/2}) b_2) \\
						&= \psi_2( b_1 \beta \circ \varepsilon(\beta(y)^{1/2}a_1^* a_2 \beta(y)^{1/2}) b_2) \\
						&= \ip{a_1 \beta(y)^{1/2} \otimes b_1, a_2 \beta(y)^{1/2} \otimes b_2}_{L^2(N_2,\psi_2) \otimes_{\beta(N_1)} L^2(N_2,\psi_2)}.
					\end{align*}
					From here it is easy to see that the asserted map extends to an isometry
					\[
					1_{N_2} L^2(M_2) \otimes_{\alpha(M_1)} L^2(M_2) 1_{N_2} \to L^2(N_2) \otimes_{\beta(N_1)} L^2(N_2),
					\]
					which is $N_2$-bimodular.  Since the support projection of $y$ is all of $1_{N_1}$, the image is also dense, so it is an isomorphism.
				\end{proof}
				
				\begin{lemma} \label{lem: composition of cokernels}
					Let $\alpha: (M_1,\varphi_1) \to (M_2,\varphi_2)$ and $\beta: (M_2,\varphi_2) \to (M_3,\varphi_3)$ be state-preserving inclusions with expectation, and let $(N_3,\psi_3)$ be a direct summand of $(M_3,\varphi_3)$.  Then $\Lambda_\alpha \circ \Lambda_\beta[(N_3,\psi_3)] = \Lambda_{\beta \circ \alpha}[(N_3,\psi_3)]$.
				\end{lemma}
				
				\begin{proof}
					Let $(N_2,\varphi_2) = \Lambda_\beta[(N_3,\varphi_3)]$ and $(N_1,\varphi_1) = \Lambda_\alpha[(N_2,\varphi_2)]$.  For $j = 1, 2, 3$, let $N_j^c$ be the complementary direct summand to $N_j$ in $M_j$.  By definition of $N_j$, we have that $N_2^c = \beta^{-1}(N_3^c)$ and $N_1^c = \alpha^{-1}(N_3^c)$.  Therefore, $N_1^c = (\beta \circ \alpha)^{-1}(N_3^c)$.  By definition, this means that $(N_1,\varphi_1) = \Lambda_{\beta \circ \alpha}[(N_3,\varphi_3)]$.
				\end{proof}
				
				\section{Factoriality of the diffuse part} \label{sec: factoriality}
				
				This section will give most of the argument for factoriality in Theorems \ref{introthm: factoriality} and \ref{introthm: fullness}.
				
				\subsection{Bimodule decomposition argument} \label{subsec: bimodule argument}
				
				The first part of the argument is based on bimodule decompositions for graph products.  We begin with a basic observation on coarse bimodules.
				
				\begin{lemma} \label{lem: coarse diffuseness}
					Let $(M,\varphi)$ be a von Neumann algebra with a faithful normal state.  Let $p$ be the projection onto the diffuse part of $M$.  Let $N \subseteq M$ be an atomic von Neumann subalgebra with state-preserving expectation $E_N$. Then the $pM$-$pM$-bimodule $p L^2(M) \otimes_N L^2(M)p$ embeds into the coarse bimodule $pL^2(M) \otimes L^2(M)p$.
				\end{lemma}
				
				\begin{proof}
					Since $p$ is central, we have
					\[
					pL^2(M) \otimes_N L^2(M)p \cong L^2(pM) \otimes_{pN} L^2(pM),
					\]
					and $pN$ is atomic.  By studying $pM$ in place of $M$, we can assume without loss of generality that $p = 1$.
					
					Fix a choice of matrix units $\{ e_{i,j}^{(k)} \colon k\in K,\ 1\leq i,j\leq N_k\}\subset N$ such that  $e_{i,i}^{(k)} \in N^\varphi$ for all $k\in K$ and $1\leq i \leq N_k$, where $K$ is some necessarily countable set and $N_k\in \N\cup\{+\infty\}$ for each $k\in K$. Then the $e_{i,j}^{(k)}$ form an orthogonal family in $L^2(N,\varphi)$, and consequently $E_N(x)$ for $x\in M$ can be expressed in terms of these matrix units as:
					\[
					E_N(x) = \sum_{k\in K}\sum_{i,j=1}^{N_k} e_{i,j}^{(k)} \frac{ \varphi(e_{j,i}^{(k)} x)}{\varphi(e_{j,j}^{(k)})}.
					\]
					Furthermore, the density determining $\varphi|_N$ is necessarily diagonal with respect to these matrix units, and therefore one has $\sigma_t^{\varphi}(e_{i,j}^{(k)}) = \left(\frac{\varphi(e_{i,i}^{(k)}) }{ \varphi(e_{j,j}^{(k)})} \right)^{it} e_{i,j}^{(k)}$ for all $t\in \R$. In particular, $\sigma_i^{\varphi}(e_{i,j}^{(k)}) = \frac{\varphi(e_{j,j}^{(k)}}{\varphi(e_{i,i}^{(k)})} e_{i,j}^{(k)}$.
					
					Now, identify $L^2(M)\otimes_N L^2(M)$ with $L^2(\langle M, e_N\rangle)$ where $e_N$ is the Jones projection onto $L^2(N,\varphi)\subseteq L^2(M,\varphi)$. For $x,y\in M$ define an $M$-bilinear map on $M e_N M$ by
					\[
					V(x e_N y):= \sum_{k\in K} \varphi(e_{1,1}^{(k)})^{-\frac12}\sum_{i=1}^{N_k} x e_{i,1}^{(k)} \otimes e_{1,i}^{(k)} b.
					\]
					A priori this is not well-defined, but we will see below that it is in fact isometric. Indeed, for $a,b,x,y\in M$ we have
					\begin{align*}
						\< V(a e_N b),  V(x e_N y) \>_{\varphi\otimes\varphi} &= \sum_{k\in K}\frac{1}{\varphi(e_{1,1}^{(k)})}\sum_{i,j=1}^{N_k} \< a e_{j,1}^{(k)} , x e_{i,1}^{(k)}\>_\varphi \< e_{1,j}^{(k)} b , e_{1,i}^{(k)} y\>_\varphi \\
						&=\sum_{k\in K} \frac{1}{\varphi(e_{1,1}^{(k)})}\sum_{i,j=1}^{N_k} \varphi(e_{1,i}^{(k)} x^* a e_{j,1}^{(k)})\varphi(y^* e_{i,j}^{(k)} b)\\
						&=\sum_{k\in K} \frac{1}{\varphi(e_{1,1}^{(k)})}\sum_{i,j=1}^{N_k} \varphi( \sigma_i^\varphi( e_{j,1}^{(k)}) e_{1,i}^{(k)} x^* a) \varphi(y^* e_{i,j}^{(k)} b)\\
						&=\sum_{k\in K}\frac{1}{\varphi(e_{1,1}^{(k)})}\sum_{i,j=1}^{N_k} \frac{\varphi(e_{1,1}^{(k)})}{\varphi(e_{j,j}^{(k)})} \varphi( e_{j,i}^{(k)} x^* a) \varphi(y^* e_{i,j}^{(k)} b) \\
						& =\sum_{k\in K} \sum_{i,j=1}^{N_k} \varphi\left( y^* e_{i,j}^{(k)} \frac{\varphi(e_{j,i}^{(k)} x^* a)}{\varphi(e_{j,j}^{(k)})} b \right)= \varphi( y^* E_N(x^* a) b) = \< a e_N b, x e_N y\>.
					\end{align*}
					Thus $V$ extends to an isometry $V\colon L^2(\< M, e_N \>) \to L^2(M)\otimes L^2(M)$, and it follows from the definition of $V$ that this is an $M$-bimodule map.
				\end{proof}
				
				\begin{lemma} \label{lem: corner of center 1}
					Consider a graph product $(M,\varphi) = \gp_{v \in \cG}(M_v, \varphi_v)$.
					Let $v \in \mathcal{V}$.
					Assume that $M_v$ has a diffuse part and let $p$ be the projection onto it.
					Then
					\[
					\mathcal{N}_{pMp}(pM_v) \subseteq p M_{\{v\} \cup S(v)}p.
					\]
				\end{lemma}
				
				\begin{proof}
					Let $\cV_1 = \{v\} \cup S(v)$.
					By the bimodule decomposition theorem for graph products (Theorem~\ref{thm: bimodule decomposition for graph products 2}), as bimodules over $M_v$,
					\[
					L^2(M) \cong L^2(M_{\cV_1}) \oplus (L^2(M_v) \otimes_{\C} L^2(M_v))^{\oplus r},
					\]
					for some $r\in \N$, and hence
					\[
					pL^2(M)p \cong pL^2(M_{\cV_1})p \oplus (pL^2(M_v) \otimes_{\C} L^2(M_v)p)^{\oplus r},
					\]
					By \cite[Proposition 4.4]{HJKENS2027}, the normalizer $\mathcal{N}_{pMp}(pM_v )$ is contained in the anti-coarse space $L^2_{\cross}(pM_v \subseteq pMp)$, which is contained in $L^2(pM_{V_1}p)$ by the above computation.
				\end{proof}
				
				\begin{lemma} \label{lem: corner of center 2}
					Consider a graph product $(M,\varphi)=\gp_{v \in \cG}(M_v, \varphi_v)$ of non-trivial von Neumann algebras.  Let $v$ and $w$ be distinct non-adjacent vertices.  Assume that $M_v$ and $M_w$ are atomic.  Let $p$ be the projection onto the diffuse part of $M_{\{v,w\}}$.  Then
					\[
					\mathcal{N}_{pMp}(pM_{\{v,w\}}) \subseteq p M_{\{v,w\} \cup (S(v) \cap S(w))} p.
					\]
				\end{lemma}
				
				\begin{proof}
					Let $\cV_1 = \{v,w\} \cup (S(v) \cap S(w))$.
					By the bimodule decomposition theorem (Theorem~\ref{thm: bimodule decomposition for graph products 2}) for graph products, as bimodules over $M_{\{v,w\}}$,
					\begin{align*}
						L^2(M) \cong L^2(M_{\cV_1}) &\oplus (L^2(M_{\{v,w\}}) \otimes_{M_v} L^2(M_{\{v,w\}})^{\oplus r_1} \\
						&\oplus (L^2(M_{\{v,w\}}) \otimes_{M_w} L^2(M_{\{v,w\}})^{\oplus r_2} \\
						&\oplus (L^2(M_{\{v,w\}}) \otimes_{\mathbb{C}} L^2(M_{\{v,w\}})^{\oplus r_3},
					\end{align*}
					hence
					\begin{align*}
						pL^2(M)p \cong pL^2(M_{\cV_1})p &\oplus (pL^2(M_{\{v,w\}}) \otimes_{M_v} L^2(M_{\{v,w\}})p)^{\oplus r_1} \\
						&\oplus (pL^2(M_{\{v,w\}}) \otimes_{M_w} L^2(M_{\{v,w\}})p)^{\oplus r_2} \\
						&\oplus (pL^2(M_{\{v,w\}}) \otimes_{\mathbb{C}} L^2(M_{\{v,w\}})p)^{\oplus r_3}.
					\end{align*}
					Since $\C$, $M_v$, and $M_w$ are atomic, the last three terms are coarse as bimodules over $pM_{\{v,w\}}$ by Lemma~\ref{lem: coarse diffuseness}.  Therefore, the normalizer must be contained in $L^2(pM_{\cV_1}p)$ by \cite[Proposition 4.4]{HJKENS2027}.
				\end{proof}
				
				\begin{corollary} \label{cor: creation of V0}
					Let $(M,\varphi)=\gp_{v \in \cG}(M_v, \varphi_v)$ be a graph product of non-trivial von Neumann algebras over a join-irreducible graph $\cG$ with $|\cV| \geq 3$.
					Then there exist $\cV_0 \subseteq \cV_1 \subseteq \cV$ such that
					\begin{enumerate}
						\item $|\cV_0| = 1$ or $2$.
						\item $\cV_1 \setminus \cV_0 = \bigcap_{v \in \cV_0} S(v)$.
						\item $\cV_1 \neq \mathcal{V}$.
						\item The projection $p$ onto the diffuse part of $M_{\cV_0}$ is non-zero and satisfies $\mathcal{N}_{pMp}(pM_{\cV_0}p) \subseteq p M_{\cV_1} p$, and in particular $\cZ(pMp) \subseteq 
						p M_{\cV_1} p$.
					\end{enumerate}
				\end{corollary}
				
				\begin{proof} First, suppose there exists $v \in \mathcal{V}$ such that $M_v$ has a diffuse summand.  Let $\cV_0 = \{v\}$ and $\cV_1 = \{v\} \cup S(v)$, so (2) holds by construction.  Since $\mathcal{G}$ is irreducible, $v$ cannot be adjacent to all other vertices, so $\cV_1$ is not all of $\cV$.  Moreover, (4) holds by Lemma~\ref{lem: corner of center 1}.
					
					Otherwise, $M_v$ is atomic for all $v$.  Since $\mathcal{G}$ is irreducible, there must exist some $w$ not adjacent to $v$.  Let $\cV_0 = \{v,w\}$ and $\cV_1 = \{v,w\} \cup (S(v) \cap S(w))$, so that (2) holds by construction.  Moreover, $\cV_1$ cannot be all of $\cV$, since then $\mathcal{G}$ would split as a graph join of $\{v,w\}$ with $S(v) \cap S(w)$ (which is nonempty since $|\cV| \geq 3$).  Therefore, (3) must hold.  Lemma~\ref{lem: corner of center 2} shows that (4) holds.
				\end{proof}
				
				\subsection{Averaging argument} \label{subsec: averaging argument}
				
				\begin{notation} \label{not: infinite copies}
					Fix a graph $\mathcal{G}$ and a vertex $w \in \cV$.  Let $\tilde{\mathcal{G}}$ be the graph obtained by creating countably many non-adjacent copies of $w$, namely, the graph with vertex set
					\[
					(\cV \setminus \{w\}) \sqcup \{w_j \}_{j \in \mathbb{N}},
					\]
					where
					\begin{enumerate}
						\item the edges between vertices in $\cV \setminus \{w\}$ are the same as those in $\cG$
						\item a vertex $v \in \cV \setminus \{w\}$ is adjacent to $w_{j}$ if and only if $v \sim w$ in $\cG$
						\item The vertices $w_j$ are non-adjacent for distinct values of $j$.
					\end{enumerate}
					Let $\iota_j: \cG \to \tilde{\cG}$ be the embedding given by mapping $\cV$ in the natural way onto $(\cV \setminus \{w\}) \cup \{w_j\}$.  Note that $\iota_0 = \iota_j|_{\cV \setminus \{w\}}$ is independent of $j$.
					
					Moreover, if $(M,\varphi) = \gp_{v \in \cG} (M_v, \varphi_v)$ is a graph product of non-trivial von Neumann algebras, let $(\tilde{M},\tilde{\varphi})$ be the graph product over $\tilde{\cG}$ where $(M_{w_j},\varphi_{w_j}) = (M_w,\varphi_w)$, and let $\alpha_j: M \to \tilde{M}$ be the embedding induced by $\iota_j$.  Note that $\alpha_0 = \alpha_j|_{M_{\cV \setminus \{w\}}}$ is independent of $j$.
				\end{notation}
				
				\begin{lemma} \label{lem: averaging trick}
					Adopt the context of Notation \ref{not: infinite copies}.
					Let $a, b \in M_w$ with $\varphi_w(a) = \varphi_w(b) = 0$.
					Let $a_j = \alpha_j(a) \in \tilde{M}$ and $b_j = \alpha_j(b) \in \tilde{M}$.
					Let $x \in M_{\cV \setminus \{w\}}$.
					Then
					\begin{equation} \label{eq: averaging statement}
						\norm*{ \frac{1}{m} \sum_{j=1}^m a_j \alpha_0(x) b_j - \varphi(ab) \alpha_0(E_{M_{S(w)}}(x)) }_{\tilde{\varphi}} \leq m^{-1/2} \max(\norm{a}_\varphi \norm{b}_\varphi, \norm{ab}_\varphi) \norm{x}_\varphi,
					\end{equation}
					so in particular
					\begin{equation} \label{eq: averaging statement 2}
						\lim_{m \to \infty} \frac{1}{m} \sum_{j=1}^m a_j \alpha_0(x) a_j = \alpha_0(E_{S(w)}(x)).
					\end{equation}
				\end{lemma}
				
				\begin{proof}
					Note that for each $j \in \mathbb{N}$, the element $\alpha_0(E_{S(w)}(x)) = \alpha_j(E_{S(w)}(x))$ commutes with $a_j$.  Thus, we can write
					\begin{equation} \label{eq: averaging decomposition}
						\frac{1}{m} \sum_{j=1}^m a_j \alpha_0(x) b_j - \alpha_0(E_{S(w)}(x)) =  \frac{1}{m} \sum_{j=1}^m a_j \alpha_0(x - E_{S(w)}(x)) b_j + \alpha_0(E_{S(w)}(x)) \left( \frac{1}{m} \sum_{j=1}^m (a_j b_j - \tilde{\varphi}(a_jb_j)) \right).
					\end{equation}
					The two sums on the right-hand side are orthogonal to each other.  Indeed, letting $W_m = \iota_0(S(w)) \cup \{w_1,\dots,w_j\}$, the second sum lies in $\tilde{M}_{W_m}$, while the first sum has conditional expectation zero onto $\tilde{M}_{W_m}$ since
					\[
					E_{\tilde{M}_{W_m}} [a_j (\alpha_0(x - E_{S(w)}(x)) b_j] = a_j E_{\tilde{M}_{W_m}}[\alpha_0(x - E_{S(w)}(x))] b_j = a_j E_{\tilde{M}_{\iota_0(S(w))}}[x - E_{\iota_0(S(w))}(x)] b_j = 0,
					\]
					where we use that $W_m \cap \iota_0(\mathcal{V} \setminus w) = \iota_0(S(w))$.  Looking at the second sum, the elements $a_j b_j - \tilde{\varphi}(a_jb_j)$ are freely independent with state zero, hence orthogonal, so we have
					\[
					\norm*{ \frac{1}{m} \sum_{j=1}^m (a_j b_j - \tilde{\varphi}(a_jb_j))}_{\tilde{\varphi}}^2 = \frac{m}{m^2} \norm{ab - \varphi(ab)}_\varphi^2 = \frac{1}{m} (\norm{ab}_\varphi^2 - |\varphi(ab)|^2).
					\]
					Since $\sum_{j=1}^m (a_jb_j - \tilde{\varphi}(a_jb_j))$ is in tensor position with $M_{\iota_0(S(w))}$, we have
					\begin{equation} \label{eq: averaging decomposition 2}
						\norm*{ \alpha_0(E_{S(w)}(x)) \left( \frac{1}{m} \sum_{j=1}^m (a_jb_j - \tilde{\varphi}(a_jb_j)) \right) }_{\tilde{\varphi}}^2 \leq \frac{1}{m} \norm{ab}_\varphi^2 \norm{E_{S(w)}(x))}_\varphi^2.
					\end{equation}
					To estimate the first term on the right-hand side of \eqref{eq: averaging decomposition}, we claim that $a_i (\alpha_0(x - E_{M_{S(w)}}(x)) b_i$ and $a_j (x - E_{M_{S(w)}}(x)) b_j$ are orthogonal for $i \neq j$.  In fact, we claim that for $x, y \in M_{\cV \setminus \{w\}}$, we have
					\begin{equation} \label{eq: inner product equality}
						\ip{a_i \alpha_0(x - E_{M_{S(w)}}(x)) b_i, a_j \alpha_0(y - E_{M_{S(w)}}(y)) b_j}_{\tilde{\varphi}} = \delta_{i=j} \norm{a}_\varphi^2 \norm{b}_\varphi^2 \ip{ x - E_{M_{S(w)}}(x), y - E_{M_{S(w)}}(y)}_{\varphi}.
					\end{equation}
					It suffices to prove the case when $x = x_1 \dots x_k$ and $y = y_1 \dots y_\ell$ are products of state-zero terms associated to $\cG$-reduced words $v_1 \dots v_k$ and $v_1', \dots, v_\ell'$ in $\cV \setminus \{w\}$.
					Both sides vanish when one of the words comes from $S(w)$, so assume each word has at least one letter not in $S(w)$.
					Thus, $w_i v_1 \dots v_k w_i$ and $w_j v_1' \dots v_\ell' w_j$ are $\tilde \cG$-reduced as well.
					If $i \neq j$, the words are distinct, so the terms $a_i \alpha_0(x - E_{M_{S(w)}}(x)) b_i$  and $a_j \alpha_0(y - E_{M_{S(w)}}(y)) b_j$ are orthogonal.
					If $i = j$, then again both sides are zero if the words $v_1 \dots v_k$ and $v_1' \dots v_\ell'$ are distinct.
					If the two words are the same, then $k = \ell$, and \eqref{eq: inner product equality} evaluates to
					\[
					\tilde{\varphi}(a_j^* a_j) \tilde{\varphi}(x_1^*y_1) \dots \tilde{\varphi}(x_\ell^* y_\ell) \tilde{\varphi}(b_j^*b_j) = \varphi(a_j^* a_j) \varphi(x_1^*y_1) \dots \varphi(x_\ell^* y_\ell) \varphi(b_j^*b_j).
					\]
					Hence, \eqref{eq: inner product equality} holds, which means in particular that
					\begin{equation} \label{eq: averaging decomposition 3}
						\norm*{ \frac{1}{m} \sum_{j=1}^m a_j \alpha_0(x - E_{M_{S(w)}}(x)) b_j }_{\tilde{\varphi}}^2 = \frac{1}{m} \norm{a}_\varphi^2 \norm{b}_\varphi^2 \norm{x - E_{M_{S(w)}}(x)}_\varphi^2.
					\end{equation}
					Plugging \eqref{eq: averaging decomposition 2} and \eqref{eq: averaging decomposition 3} into \eqref{eq: averaging decomposition}, we obtain
					\begin{align*}
						\norm*{\frac{1}{m} \sum_{j=1}^m a_j \alpha_0(x) a_j - \alpha_0(E_{S(w)}(x))}_{\tilde{\varphi}}^2 &= \frac{1}{m} \norm{a}_\varphi^2 \norm{b}_\varphi^2 \norm{x - E_{M_{S(w)}}(x)}_\varphi^2 + \frac{1}{m} \norm{ab}_\varphi^2 \norm{E_{M_{S(w)}}(x)}_\varphi^2 \\
						&\leq  \frac{1}{m} \max(\norm{a}_\varphi \norm{b}_\varphi, \norm{ab}_\varphi)^2 \left( \norm{x - E_{M_{S(w)}}(x)}_\varphi^2 + \norm{E_{M_{S(w)}}(x)}_\varphi^2 \right) \\
						&= \frac{1}{m} \max(\norm{a}_\varphi \norm{b}_\varphi, \norm{ab}_\varphi)^2 \norm{x}_\varphi^2.
					\end{align*}
					This establishes \eqref{eq: averaging statement}, from which \eqref{eq: averaging statement 2} is immediate.
					\cmnt{this proof had a lot of $a_i(\cdots)a_i$ which I'm pretty sure were all meant to be $a_i(\cdots)b_i$, but I was making the change on autopilot by the end so a sanity-check would be appreciated.}
				\end{proof}
				
				\begin{lemma} \label{lem: pushing the center}
					Let $(M,\varphi)=\gp_{v \in \cG}(M_v, \varphi_v)$ be a graph product of non-trivial von Neumann algebras over a graph $\mathcal{G}$.
					Let $\cV_0 \subseteq \cV_1 \subset \cV$ and $w \in \cV \setminus \cV_1$.
					Let $p$ be a non-zero central projection in the diffuse part of $M_{\cV_0}$.
					Suppose that either $E_{M_{S(w)}}(p) = p$ or $E_{M_{S(w)}}(p)$ is invertible.
					\begin{enumerate}[(1)]
						\item If $u \in \mathcal{U}(pM_{\cV_1}p)$\footnote{Since $pM_wp$ is not a subalgebra, we cannot write item (1) as a statement about normalizers in the usual sense.} and $t \in \R$ such that $uap =  p\sigma_t^\varphi(a)u$ for all $a \in M_w$, then $u$ must lie in $pM_{\cV_1 \cap S(w)}p$.
						\item In particular, $p M_{\cV_1} p \cap \cZ(pMp) \subseteq p M_{\cV_1 \cap S(w)} p$.
					\end{enumerate}
				\end{lemma}

				\begin{proof}
					Let $u$ satisfy (1).  Adopt Notation~\ref{not: infinite copies} so that in particular $\tilde{\cG}$ is the graph obtained by adding infinitely many copies of $w$ and $(\tilde{M},\tilde{\varphi})$ is the corresponding graph product.
					Fix $b \in M_w$ self-adjoint with $\varphi_w(b) = 0$ and $\varphi_w(b^2) = 1$, let $a = \sigma_t^\varphi(b)$, and let $a_j$, $b_j$ be as in Lemma~\ref{lem: averaging trick}.
					By assumption (1), we have $ubp = pau$ and hence also $\alpha_0(u) b_j \alpha_0(p) = \alpha_0(p) a_j \alpha_0(u)$ in $\tilde{M}$ for each $j \in \mathbb{N}$.
					Observe that
					\begin{equation} \label{eq: application of averaging}
						\frac{1}{m} \sum_{j=1}^m \alpha_0(p)a_j \alpha_0(u) b_j \alpha_0(p)  = \alpha_0(u) \frac{1}{m} \sum_{j=1}^m \alpha_0(p)b_j\alpha_0(p)b_j \alpha_0(p).
					\end{equation}
					Note that the right multiplication by $p$ is bounded on $L^2(M,\varphi)$ since $p$ is in the centralizer of $(M_{\cV_1},\varphi_{\cV_1})$.
					Applying Lemma~\ref{lem: averaging trick} to both sides of \eqref{eq: application of averaging} as $m \to \infty$, we get
					\[
					\varphi(ab) \alpha_0(p) \alpha_0(E_{M_{S(w)}}(u)) \alpha_0(p) = \varphi(b^2) \alpha_0(u) \alpha_0(p) \alpha_0(E_{M_{S(w)}}(p)) \alpha_0(p) = \alpha_0(u) \alpha_0(p) \alpha_0(E_{M_{S(w)}}(p)) \alpha_0(p).
					\]
					Since $\alpha_0$ is an isomorphism onto its image,
					\[
					\varphi(ab) p E_{M_{S(w)}}(u) p = u p E_{M_{S(w)}}(p) p,
					\]
					and since $p \in M_{V_0}$ and $u \in pM_{V_1}p$, we have
					\[
					\varphi(ab) p E_{M_{\cV_1 \cap S(w)}}(u) p = u p E_{M_{\cV_0 \cap S(w)}}(p) p.
					\]
					In case that $E_{M_{\cV_0 \cap S(w)}}(p) = p$, we have $u = \varphi(ab) p E_{M_{\cV_1 \cap S(w)}}(u) p \in p M_{\cV_1 \cap S(w)}p$.  On the other hand, suppose that $E_{M_{\cV_0 \cap S(w)}}(p)$ is invertible with inverse $y$.  Since $p$ is central in $M_{\cV_0}$, we have
					\[
					p E_{M_{\cV_1 \cap S(w)}}(u)yp = p E_{M_{\cV_1 \cap S(w)}}(z) p y = u p E_{M_{\cV_0 \cap S(w)}}(p) py = pu E_{M_{\cV_0 \cap S(w)}}(p)yp = pup = u,
					\]
					which shows that $u \in p M_{\cV_1 \cap S(w)} p$ as desired.  Claim (2) is immediate since every unitary in $p M_{\cV_1} p \cap \cZ(pMp)$ satisfies the hypotheses of (1) with $t = 0$.
				\end{proof}
				
				\begin{lemma} \label{lem: expectation invertibility}
					Let $(M,\varphi)$ be the free product of non-trivial von Neumann algebras $(M_1,\varphi_1)$ and $(M_2,\varphi_2)$.  Let $p$ be the projection onto the diffuse part of $M$.  Then $E_{M_1}(p)$ is invertible.
				\end{lemma}
				
				\begin{proof}
					Let $p_1$, \dots, $p_m$ be the projections onto the atomic summands of $M$.
					Let $q$ be the projection onto the diffuse part of $M_1$ and let $q_1$, $q_2$, \dots be the projections onto the atomic factor summands of $M_1$
					By Remark~\ref{rem: free product discrete projections}.(2), we have $p_j \leq q_{f(j)}$ for some function $f$, and for each $i$,
					\[
					\sum_{j \in f^{-1}(i)} \varphi(p_j) < \varphi(q_i).
					\]
					Since $E_{M_1}(p_j) \in \cZ(M_1)$ and is bounded by $q_{f(j)}$, we have
					\[
					E_{M_1}(p_j) = \frac{\varphi(p_j)}{\varphi(q_{f(j)})} q_{f(j)}.
					\]
					Therefore,
					\[
					E_{M_1}(p) = 1 - \sum_{j=1}^m E_{M_1}(p_j) = 1 - \sum_{j=1}^m \frac{\varphi(p_j)}{\varphi(q_{f(j)})} q_{f(j)} = 1 - \sum_i \left( \frac{1}{\varphi(q_i)} \sum_{j \in f^{-1}(i)} \varphi(p_j) \right) q_i.
					\]
					There are only finitely many $q_i$s that have a non-zero contribution.  Moreover, the coefficient in front of each $q_j$ is strictly less than $1$.  Hence, $E_{M_1}(p)$ is invertible, as desired.
				\end{proof}
				
				\begin{lemma} \label{lem: destroying the center}
					Let $\cG$ be a join-irreducible graph with $|\cV| \geq 3$.
					Let $\cV_0 \subseteq \cV_1$ be as in Corollary~\ref{cor: creation of V0} and let $p$ be the projection onto the diffuse part of $M_{\cV_0}$.
					\begin{enumerate}
						\item If $u \in \mathcal{U}(pMp)$ and $t \in \R$ satisfy $uxu^* = \sigma_t^\varphi(x)$ for all $x \in pMp$, then $u \in pM_{\cV_0}$.
						\item $pMp$ is a factor.
					\end{enumerate}
				\end{lemma}
				
				\begin{proof}
					(1) Observe that $p$ is in the center of $M_{\cV_0}$, hence in the centralizer of $\varphi|_{M_{\cV_0}}$, hence in the centralizer of $\varphi$.  Suppose that $u$ satisfies (1).  Since $M_{\cV_0}$ is invariant under $\sigma_t^\varphi$ and $p$ is fixed, we know that $pM_{\cV_0}p$ is invariant, and hence $u$ is in the normalizer of $pM_{\cV_0} p$.  By Corollary \ref{cor: creation of V0}, we have $u \in p M_{\cV_1} p$.
					
					Now let $\cW \subseteq \cV_1 \setminus \cV_0$ be a minimal subset such that $u \in p M_{\cV_0 \cup \cW} p$; such a minimal subset must exist because we can take the intersection of all such subsets, and $\bigcap_i M_{\cV_0 \cup \cW_i} = M_{\cV_0 \cup \bigcap_i \cW_i}$, which follows from examination of the $L^2$-spaces.
					
					We claim that $\cW$ is empty.  Suppose not.  Since $\cG$ is irreducible, there must be some vertices $w_1 \in \cW$ and $w_2 \in \mathcal{V} \setminus \cW$ which are not adjacent.  In fact, since every vertex in $\cW$ is adjacent to $\cV_0$, we have $w_2 \in \mathcal{V} \setminus (\cW \cup \cV_0)$.  We observe three cases:
					\begin{itemize}
						\item If $w_2$ is not adjacent to any of the vertices in $\cV_0$, then $E_{M_{S(w_2)}}(p) = \varphi(p)$ which is invertible.
						\item If $w_2$ is adjacent to all the vertices in $\cV_0$, then $E_{M_{S(w_2)}}(p) = p$.
						\item If $|\cV_0| = 2$, and if $w_2$ is adjacent one vertex in $v \in \cV_0$ and not adjacent to the other vertex $v' \in \cV_0$, then $E_{M_{S(w_2)}}(p) = E_{M_v}(p)$ is invertible by Lemma \ref{lem: expectation invertibility}.
					\end{itemize}
					Therefore, we can apply Lemma \ref{lem: pushing the center} to $\cV_0 \subseteq \cV_0 \cup \cW$ to conclude that
					\[
					u \in p M_{(\cV_0 \cup \cW) \cap S(w_2)} p.
					\]
					Since $w_1 \in \cW \setminus S(w)$, this contradicts minimality of $\cW$.  Hence, $\cW$ is empty, so $u$ is in $p M_{\cV_0} p$.
					
					(2) From part (1), we know that if $u \in \cZ(pMp)$, then $u$ must be in $pM_{\cV_0}p$.  Next, let $w \in \cV \setminus \cV_1$; then $w$ cannot be adjacent to all the vertices of $\cV_0$.  Then $M_{\cV_0 \cup \{w\}}$ is a free product of two algebras which are not both two-dimensional.  Indeed,
					\begin{itemize}
						\item If $|\cV_0| = 1$ and $\cV_0 = \{v\}$, then $M_{\cV_0 \cup \{w\}} = M_v * M_w$ where the first term is diffuse.
						\item If $|\cV_0| = 2$ and $\cV_0 = \{v,v'\}$, then say that $w$ is not adjacent to $v$.  Then $M_{\cV_0 \cup \{w\}} = M_v * M_{\{v',w\}}$ and the second term has dimension greater than $2$.
					\end{itemize}
					Thus, by Ueda's theorem, the diffuse part of $M_{\cV_0 \cup \{w\}}$ is a factor.  Since $p$ is contained in the diffuse part, we see that $p M_{\cV_0 \cup \{w\}} p$ is a factor, so
					\[
					\cZ(pMp) = pM_{\cV_0}p \cap \cZ(pMp) \subseteq \cZ(p M_{\cV_0 \cup \{w\}} p) = \C p,
					\]
					so $pMp$ is a factor as claimed.
				\end{proof}
				
				\subsection{Isolating the diffuse component} \label{subsec: central support}
				
				For a projection $p$ in a von Neumann algebra $M$, we denote by $\mathcal{C}_M(p)$ its central support in $M$, which can be described as
				\[
				\mathcal{C}_M(p) = \bigvee_{u \in U(M)} upu^*.
				\]
				Note that if $p \in N \subseteq M$, then $\mathcal{C}_M(p) = \mathcal{C}_M(\mathcal{C}_N(p))$.
				
				\begin{lemma} \label{lem: same central support}
					Assume $\mathcal{G}$ is join-irreducible with $|\mathcal{V}| \geq 3$.
					Fix pairs of distinct vertices $v_1 \not \sim v_2$ and $w_1 \not \sim w_2$.
					Let $p$ and $q$ be non-zero projections in the diffuse parts of $M_{\{v_1,v_2\}}$ and $M_{\{w_1,w_2\}}$ respectively.
					Then $\mathcal{C}(p) = \mathcal{C}(q)$.
				\end{lemma}
				
				\begin{proof}
					First, we claim that any two projections in the diffuse part of $M_{\{v_1,v_2\}}$ have the same central support.  Since $\mathcal{G}$ is irreducible with $|\cV| \geq 3$, there is some other vertex $w$ that is not adjacent to both $v_1$ and $v_2$ (and so without loss of generality $w \not \sim v_1$).  Then $M_{\{v_1,v_2,w\}} = M_{v_1} * M_{\{v_2,w\}}$ and $\dim M_{\{v_2,w\}} > 2$.  Thus, by Ueda's theorem, the diffuse part of $M_{\{v_1,v_2,w\}}$ is a factor, and so any two projections in it have the same central support in $M_{\{v_1,v_2,w\}}$, and in particular the same central support in $M$.
					
					Now consider general pairs $\{v_1,v_2\}$ and $\{w_1,w_2\}$ of non-adjacent vertices.  Since $\mathcal{G}$ is join-irreducible, $\mathcal{G}^c = (\mathcal{V},\cE^c)$ is connected.  Hence, there exists $m \geq 2$ and $v_3$, \dots, $v_m \in \mathcal{V}$ with
					\[
					v_1 \not \sim v_2 \not \sim v_3 \not \sim \dots \not \sim v_m \not \sim v_{m+1}
					\]
					and $v_m = w_1$ and $v_{m+1} = w_2$.
					Let $p_1 = p$ and $p_m = q$, and for each $j = 2, \ldots, m-1$ choose $p_j$ a non-zero projection in the diffuse part of $M_{\{v_j, v_{j+1}\}} = M_{v_j} \ast M_{v_{j+1}}$.  We claim that $\mathcal{C}(p_j) = \mathcal{C}(p_{j-1})$.  If $v_{j-1} = v_{j+1}$, then $\mathcal{C}(p_{j-1}) = \mathcal{C}(p_j)$ since we showed above that any two projections in $M_{\{v_{j-1},v_j\}}$ have the same central support.  Otherwise, $M_{\{v_{j-1},v_j,v_{j+1}\}}$ is the free product of $M_{v_j}$ and $M_{\{v_{j-1},v_{j+1}\}}$ which has dimension greater than $2$.
					Thus, by Ueda's theorem, the diffuse part of $M_{\{v_{j-1},v_j,v_{j+1}\}}$ is a factor.
					Since $p_{j-1}$ and $p_j$ are non-zero projections in the diffuse part, we have $\mathcal{C}(p_{j-1}) = \mathcal{C}(p_j)$.
					Therefore, $\mathcal{C}(p) = \mathcal{C}(p_2) = \dots = \mathcal{C}(p_{m-1}) = \mathcal{C}(q)$.
				\end{proof}
				
				\begin{lemma} \label{lem: atomicity}
					Let $\mathcal{G}$ be join-irreducible with $|\mathcal{V}| \geq 3$.
					Fix a graph product $(M,\varphi) = \gp_{v \in \cG} (M_v, \varphi_v)$.
					In light of Lemma~\ref{lem: same central support}, let $z$ be the common value of $\mathcal{C}(p)$ for non-zero projections $p$ in the diffuse part of $M_{\{v,w\}}$ for vertices $v \not \sim w$.
					Let $(N,\psi)$ be the summand of $(M,\varphi)$ given as $N = (1-z)M$ and $\pi: M \to N$ the projection.
					For $S \subseteq \cV$, denote $(N_S,\psi_S) = \Lambda_{\alpha_S}[(N,\psi)]$ where $\alpha_S: M_S \hookrightarrow M$ is the inclusion map.
					\begin{enumerate}
						\item Each $N_{\{v\}}$ is finite-dimensional.
						\item The images $(N_{\{v\}})_{v \in \mathcal{V}}$ commute with each other.
						\item $N$ is amenable, and if $\mathcal{G}$ is finite, then $N$ is finite-dimensional.
					\end{enumerate}
				\end{lemma}
				
				\begin{proof}
					(1) Fix $v \in \cV$, and let $w \in \cV$ with $v \not \sim w$.
					We have that $N_{\{v,w\}}$ is contained in the atomic part of $M_{\{v,w\}}$, since the diffuse part of $M_{\{v,w\}}$ is contained in $zM$ by definition of $z$.
					By Ueda's theorem, the atomic part of $M_{\{v,w\}}$ is finite-dimensional.
					By Lemma~\ref{lem: composition of cokernels}, we have a chain of injective $*$-homomorphisms $N_{\{v\}} \to N_{\{v,w\}} \to N$, and so $N_v$ is finite-dimensional.
					By join-irreducibility of $\mathcal{G}$, every vertex $v$ has some $w$ that is not equal or adjacent to it.
					Hence, $N_{\{v\}}$ is finite-dimensional for every $v \in \mathcal{V}$.
					
					(2) Fix two distinct vertices $v$ and $w$.
					If $v \sim w$, then $M_v$ and $M_w$ are in tensor position.
					Thus, $N_v$ and $N_w$ commute in $M$, and hence their images in $N$ also commute.
					On the other hand, suppose that $v \not \sim w$.
					By Remark~\ref{rem: free product discrete projections}.(3), the images of $M_v$ and $M_w$ in the atomic part of $M_{\{v,w\}}$ commute.
					In particular, the images of $N_v$ and $N_w$ in $N_{\{v,w\}}$ commute.  Hence, their images in $N$ commute as well.
					
					(3) Since $M$ is generated by $(M_v)_{v \in \mathcal{V}}$, we see that $N$ is generated by $(\pi(M_v))_{v \in \mathcal{V}}$.  The images $\pi(M_v) = \pi(N_v)$ commute with each other and each $N_v$ is finite-dimensional.  Hence, the algebra generated by $\pi(N_v)$ over $v$ in any finite subset of $\cV$ is finite-dimensional.  In particular, if $\cV$ is finite, then $N$ is finite-dimensional.  For infinite $\cV$, $N$ is the inductive limit of subalgebras $\bigvee_{v \in F} \pi(N_v)$ over finite subsets $F$ of the vertices, and hence it is approximately finite-dimensional and amenable.
				\end{proof}
				
				\begin{theorem} \label{thm: factoriality}
					Let $(M,\varphi)=\gp_{v \in \cG}(M_v, \varphi_v)$ be a graph product of of non-trivial von Neumann algebras over a join-irreducible graph $\cG$ with $|\cV|\geq 3$.  Let $z$ be the common value of $\mathcal{C}(p)$ for projections $p$ in the diffuse part of $M_{\{v,w\}}$ for vertices $v \not \sim w$.
					\begin{enumerate}
						\item $zM$ is a factor.
						\item $(1-z)M$ is amenable, and if $\cG$ is finite, $(1-z)M$ is finite-dimensional.
						\item $\T(zM) = \T(M) = \{t \in \R: \sigma_t^{\varphi_v} = \id \text{ for all } v \in \mathcal{V} \}$.
					\end{enumerate}
				\end{theorem}
				
				\begin{proof}
					\textbf{(1):} By Corollary~\ref{cor: creation of V0} and Lemma~\ref{lem: destroying the center}, there exists $\cV_0 \subseteq \cV$ with $|\cV_0| \in \{1,2\}$ such that, letting $p$ be the projection onto the diffuse part of $M_{\cV_0}$, the algebra $pMp$ is a factor.
					If $|\cV_0| = 2$, then $z = \mathcal{C}_M(p)$ by definition.
					If $|\cV_0| = 1$ and $\cV_0 = \{v\}$, then fix $w$ not adjacent to $v$, and note that $p$ is in the diffuse part of $M_{\{v,w\}} \cong M_v * M_w$, which is a factor by Ueda's theorem.
					Thus, $\mathcal{C}_{M_{\{v,w\}}}(p)$ is the projection $q$ onto the diffuse part of $M_{\{v,w\}}$, and hence $\mathcal{C}_M(p) = \mathcal{C}_M(q) = z$.
					Since $\mathcal{C}(p) = z$ and $pMp$ is a factor, we know that $zM$ is a factor.\\
					
					\noindent\textbf{(2):} This is proved in Lemma~\ref{lem: atomicity}.\\
					
					\noindent\textbf{(3):} One has $\{t \in \R: \sigma_t^{\varphi_v} = \id \text{ for all } v \in \mathcal{V} \} \subseteq \T(M) \subseteq \T(zM)$, where the first inclusion is immediate and the last follows from Remark~\ref{rem: T set}.
					
					It remains to show $\T(zM) \subseteq \{t \in \R: \sigma_t^{\varphi_v} = \id \text{ for all } v \in \mathcal{V} \}$.
					Since $\mathcal{G}$ is irreducible, every vertex has some other vertex that is not adjacent to it.
					Therefore, it suffices to show that for every non-adjacent pair $v \not\sim w$, we have $\T(zM) \subseteq \{t \in \R: \sigma_t^{\varphi_v} = \sigma_t^{\varphi_w} = \id \}$.
					Suppose that $t \in \T(zM)$, and write $\sigma_t^{\varphi} = \ad_u$ for some unitary $u \in zM$; fix $v \not\sim w$.
					We proceed in three cases:
					\begin{itemize}
						\item \textbf{Case 1:} Suppose that one of the vertices, without loss of generality $v$, has a diffuse summand in $M_v$.
						Let $p$ be the projection onto the diffuse part of $M_v$, which we note is dominated by $z$ by Lemma~\ref{lem: same central support}.
						Also note that $p\in M_v^{\varphi_v}$ implies it commutes with $u$ and hence $pu$ is a unitary in $p Mp$.
						Applying Lemma~\ref{lem: destroying the center} to $pu$ with $\cV_0 = \{v\}$, we obtain that $pu \in pM_v$.
						Recalling that the inclusion $M_{\{v,w\}} \to M$ and the corner with respect to $p$ preserve the modular automorphism group, we conclude that the modular automorphism group of $pM_{\{v,w\}} p$ is inner.
						Let $q$ be the projection onto the diffuse part of $M_{\{v,w\}}$.
						Since $p M_{\{v,w\}} p$ is a corner of $qM_{\{v,w\}}$ with respect to a projection $p$ in the centralizer, Lemma~\ref{lem: T set of corner} shows that $t \in \T(qM_{\{v,w\}})$.
						By Ueda's theorem \cite[Theorem 4.1]{UedaTypeIIIfreeproduct}, we have $\T(qM_{\{v,w\}}) = \{t \in \R: \sigma_t^{\varphi_v} = \sigma_t^{\varphi_w} = \id \}$.
						
						\item \textbf{Case 2:} Suppose that both $M_v$ and $M_w$ are atomic, but $\dim M_v + \dim M_w \geq 5$.
						Let $\cV_0 = \{v,w\}$, and let $p$ be the projection onto the diffuse part of $M_{\{v,w\}}$.
						As we have $p\leq z$ and $pu$ is a unitary in $pMp$.
						By Lemma~\ref{lem: destroying the center}, we have $pu \in pM_{\cV_0}$.
						Therefore, $t \in \T(pM_{\cV_0}) = \T(p M_{\{v,w\}})$.
						By Ueda's theorem \cite[Theorem 4.1]{UedaTypeIIIfreeproduct}, we have $\T(pM_{\{v,w\}}) = \{t \in \R: \sigma_t^{\varphi_v} = \sigma_t^{\varphi_w} = \id \}$.
						
						\item \textbf{Case 3:} Suppose that both $M_v$ and $M_w$ are two-dimensional.
						Then $\varphi_v$ and $\varphi_w$ are necessarily tracial, so $\{t \in \R: \sigma_t^{\varphi_v} = \sigma_t^{\varphi_w} = \id \} = \R$, which contains $\T(zM)$ trivially.
					\end{itemize}
					Therefore, we have $\T(zM) \subseteq \{t \in \R: \sigma_t^{\varphi_v} = \sigma_t^{\varphi_w} = \id \}$ for every pair of non-adjacent vertices $v$ and $w$ as asserted.
				\end{proof}
				
				\section{Fullness of the diffuse part} \label{sec: fullness}
				
				In this section, we show fullness of the diffuse part of the graph product in the case where $\cG$ is finite and join-irreducible with $|\cV| \geq 3$.  The argument follows a similar outline to the one in the previous section, but replacing containment of bimodules with weak containment.  Thus, the casework and tools are mildly more complex than those used in the previous section.  In this section, we use Ocneanu ultrapowers $M^\omega$ of a von Neumann algebra $M$ with faithful normal state $\varphi$; for background, see \cite{AndoHaag14,Ando2023ultraproducts}.
				
				\subsection{Weak containment of bimodules and co-amenability}
				
				\begin{definition}
					Let $M$ and $N$ be von Neumann algebras.
					Let $\mathcal{H}_1$ and $\mathcal{H}_2$ be $M$-$N$-bimodules.
					We say $\mathcal{H}_1 \prec \mathcal{H}_2$, or $\mathcal{H}_1$ is \emph{weakly contained in} $\mathcal{H}_2$, if for all $T \in M \otimes_{\alg} N^{\operatorname{op}}$, we have
					\[
					\norm{T}_{B(\mathcal{H}_1)} \leq \norm{T}_{B(\mathcal{H}_2)},
					\]
					where $T$ acts on $\mathcal{H}_j$ by left-right multiplication.
				\end{definition}
				
				\begin{definition}
					Let $M$ and $N$ be von Neumann algebras.
					Let $\mathcal{H}$ be an $M$-$N$-bimodule.  Let $\omega$ be a free ultrafilter on $\bN$ (or any index set).  The ultrapower is defined as a Banach space by
					\[
					\mathcal{H}^\omega = \left\{ (h_i)_{i \in \bN}: \sup_i \norm{h_i} < \infty \right\} / \left\{ (h_i)_{i \in \bN}: \lim_{i \to \omega} \norm{h_i} = 0\right\}.
					\]
					It is easy to check that the inner product and $M$-$N$-bimodule structure extend uniquely to $\mathcal{H}^\omega$.
				\end{definition}
				
				\begin{remark}
					It is immediate to check that $\mathcal{H}$ embeds into $\mathcal{H}^\omega$ as an $M$-$N$-bimodule.
					Conversely, since the bimodule structure on $\mathcal{H}^\omega$ is obtained by the coordinate-wise $M$-$N$ action, $\mathcal{H}^\omega \prec \mathcal{H}$.
				\end{remark}

				\begin{lemma} \label{lem: bimodules and relative commutants}
					Let $(M_0,\varphi_0) \subseteq (M_1,\varphi_1) \subseteq (M_2,\varphi_2)$ be inclusions with expectation and suppose that $M_0$ is a factor.  Assume that $L^2(M_2)$ admits an $M_0$-$M_0$-bimodule decomposition
					\[
					L^2(M_2) = L^2(M_1) \oplus \mathcal{H} \text{ such that } L^2(M_0) \not \prec \mathcal{H}.
					\]
					Let $\omega$ be a free ultrafilter on some index set $I$.  Then
					\[
					M_0' \cap M_2^\omega \subseteq M_1^\omega.
					\]
				\end{lemma}
				
				\begin{proof}
					Let $z \in M_0' \cap M_2^\omega$.  Since $M_0' \cap M_2^\omega$ is a von Neumann algebra, we can break $z$ into operator real and imaginary parts, so it suffices to prove the claim when $z$ is self-adjoint, and in this case the representing sequence $z_i$ can also be chosen self-adjoint.  Note that there is a canonical map $\Phi: M_2^\omega \to L^2(M_2)^\omega$ since if $(x_i)$ is a bounded sequence in $M_2$ such that $\norm{x_i}_\varphi^{\sharp} \to 0$, then the corresponding GNS vectors $\widehat{x}_i \in L^2(M_2)$ satisfy $\norm{\widehat{x}_i}_{L^2(M_2,\varphi_2)} \to 0$. Here $\norm{x}_\varphi^{\sharp} = (\norm{x}_\varphi^2 + \norm{x^*}_\varphi^2)^{1/2}$, and $*$-strong operator topology convergence on bounded nets is metrized by this norm.
					
					Note that for $a \in M_0$, we have $\Phi(az) = \Phi(za)$ since $\norm{az_i - z_i a}_\varphi^{\sharp} \to 0$ as $i \to \omega$.  We claim that there is a bounded $M_0$-$M_0$-bimodule map $\gamma: L^2(M_0) \to L^2(M_2)^\omega$ given by $\gamma(\widehat{a}) = \Phi(za) = \Phi(az)$ for $a \in M_0$.  Note that
					\[
					\norm{\Phi(za)}_{L^2(M_2)^\omega} = \lim_{i \to \omega} \norm{z_ia}_{\varphi} \leq \lim_{i \to \omega} \norm{z_i}_{M_2} \norm{a}_{\varphi}.
					\]
					Since the representing sequence $z_i$ can be chosen with $\norm{z_i}_{M_2} \leq \norm{z}_{M_2^\omega}$, we have
					\[
					\norm{\Phi(za)}_{L^2(M_2)^\omega} \leq \norm{z}_{M_2^\omega} \norm{\widehat{a}}_{L^2(M_0)},
					\]
					which shows the map is bounded.  Moreover, $\gamma$ is a left-$M_0$-module map since $\gamma(a \widehat{b}) = \gamma(\widehat{ab}) = \Phi(abz) = a \Phi(bz) = a \gamma(\widehat{b})$.  Additionally, if $c$ is an analytic element for $\sigma_t^{\varphi_0}$ and $c' = \sigma_{-i/2}^{\varphi_0}(c)$, then
					\[
					\gamma(\widehat{b} \cdot c) = \gamma(\widehat{bc'}) = \Phi(zbc') = [\widehat{zb} \cdot c]_{i \to \omega} = \Phi(zb) \cdot c.
					\]
					Thus, $\gamma$ is a bimodule map with $\norm{\gamma} \leq \norm{z}_{M_2^\omega}$.
					
					Recall that, by assumption, we also have
					\[
					L^2(M_2)^\omega \cong L^2(M_1)^\omega \oplus \mathcal{H}^\omega.
					\]
					Writing
					\[
					z^{(1)} = E_{M_1^\omega}(z), \qquad z^{(2)} = z - z_1,
					\]
					we have
					\[
					\Phi(z^{(1)}) \in L^2(M_1)^\omega, \qquad \Phi(z^{(2)}) \in \mathcal{H}^\omega.
					\]
					The maps $\gamma_1$ and $\gamma_2$ corresponding to $z_1$ and $z_2$ satisfy $\gamma = \gamma_1 \oplus \gamma_2$ with respect to the direct sum decomposition of $L^2(M_2)^\omega$.
					Note that any bimodule map from $L^2(M_0) \to \mathcal{H}^\omega$ defines a bimodule self-map on $\mathcal{K} := L^2(M_0) \oplus \mathcal{H}^\omega$ which acts by zero on the second component.
					Bimodule maps on $\mathcal{K}$ are the commutant of the von Neumann algebra generated by $M_0 \otimes M_0^{\operatorname{op}}$, and in particular, they are closed under polar decomposition.
					Thus, let $\gamma_2 = \alpha \beta$ where $\beta$ is a positive element and $\alpha$ is a partial isometry whose source projection is the range projection of $\beta$, and $\beta$ is a bimodule map on $L^2(M_0)$ and $\alpha$ is a bimodule map $L^2(M_0) \to \mathcal{H}^\omega$.
					Now $\beta$ is in the commutant of the left action of $M_0$ on $L^2(M_0)$, also the right action, so it is in $M_0' \cap (JM_0J)' = M_0 \cap M_0' = \C$.
					So if $\beta$ is non-zero, then $\alpha$ is an isometric embedding of $L^2(M_0)$ into $\mathcal{H}^\omega$.
					This implies that $L^2(M_0) \prec \mathcal{H}^\omega \prec \mathcal{H}$.
					Therefore, $L^2(M_0) \not \prec \mathcal{H}$ implies that $\gamma_2 = 0$.
					In particular, $\gamma_2(\widehat{1}) = \Phi(z^{(2)}) = 0$.
					This means that
					\[
					\norm{z^{(2)}}_{\varphi^\omega} = \lim_{i \to \omega} \norm{z_i - E_{M_1}(z_i)}_{\varphi} = 0.
					\]
					Since $z_i$ is self-adjoint, this means that $\norm{z_i - E_{M_1}(z_i)}_{\varphi}^{\sharp} \to 0$ and so $z \in M_1^\omega$.
				\end{proof}
				
				Recall that an inclusion of von Neumann algebras $N\subseteq M$ is said to be \emph{co-amenable} if there exists a (not necessarily normal or faithful) conditional expectation from $N'$ to $M'$. By \cite[Theorem 2.4]{BMO2020}, this is equivalent to
				\[
				{}_M L^2(M)_M \prec {}_M L^2(M) \otimes_N L^2(M)_M,
				\]
				and for the purposes of this section we will use the latter as our definition of co-amenability.
				
				We will use the following fact, which shows that $M_1 * M_2$ is essentially never coamenable over $M_1$.  While our argument is based on elements of \cite{UedaTypeIIIfreeproduct} and \cite[Lemma C.2]{tesseract}, the study of coamenability in free products has a long history (see e.g.\
				\cite{OP2010,KuroshType,CartanAFP,DKEP2023}).
				
				\begin{proposition}\label{prop: no coamenability in free products}
					Consider a free product of non-trivial von Neumann algebras
					\[
					(M,\varphi) = (M_1,\varphi_1) * (M_2,\varphi_2).
					\]
					If $\max(\dim{M_1}, \dim{M_2}) \geq 3$, then $M_1\subseteq M$ is \emph{not} coamenable.
					In particular, if $p$ is the projection onto the diffuse part of $M$, then as $pM$-bimodules
					\begin{equation} \label{eq: non coamenability}
						pL^2(M) \not \prec pL^2(M) \otimes_{pM_1} pL^2(M).
					\end{equation}
				\end{proposition}
				
				\begin{proof}
					First, let us explain the relationship between coamenability and \eqref{eq: non coamenability}.  Since $p$ is central in $M$, we have
					\begin{align*}
						L^2(M) &\cong pL^2(M) \oplus (1 - p)L^2(M) \\
						L^2(M) \otimes_{M_1} L^2(M) &\cong pL^2(M) \otimes_{M_1} L^2(M)p \oplus (1-p) L^2(M) \otimes_{M_1} L^2(M) (1 - p).
					\end{align*}
					Recall from Ueda's theorem that $(1-p)M$ is finite-dimensional, and hence the $1-p$ terms in both decompositions are finite-dimensional.  Thus,
					\[
					L^2(M) \prec L^2(M) \otimes_{M_1} L^2(M) \iff pL^2(M) \prec pL^2(M) \otimes_{M_1} L^2(M)p.
					\]
					In other words, non-coamenability of $M_1$ inside $M$ is equivalent to \eqref{eq: non coamenability}.
					
					To prove \eqref{eq: non coamenability}, we first reduce to the case where $M_1$ is diffuse.  Let $p_1$ be the projection onto the diffuse part of $M_1$.  Note that
					\[
					pL^2(M) \otimes_{M_1} L^2(M)p \cong pL^2(M)p_1 \otimes_{p_1M_1} p_1L^2(M)p \oplus pL^2(M)(1-p_1) \otimes_{(1-p_1)M_1} (1-p_1)L^2(M)p.
					\]
					Since $pM$ is a factor by Ueda's theorem (Theorem~\ref{thm: Ueda}), we have that $pL^2(M) \prec pL^2(M) \otimes_{M_1} L^2(M)p$ implies either
					\[
					pL^2(M) \prec pL^2(M)p_1 \otimes_{p_1M_1} p_1L^2(M)p \qquad \text{ or } \qquad pL^2(M)(1-p_1) \otimes_{(1-p_1)M_1} (1-p_1)L^2(M)p
					\]
					(see \cite[Lemma 6.1]{tesseract} and \cite[Theorem 1.5]{FellSpaces}).  Since $(1 - p_1) M_1$ is atomic, $pL^2(M)(1-p_1) \otimes_{(1-p_1)M_1} (1-p_1)L^2(M)p$ is coarse by Lemma \ref{lem: coarse diffuseness}.  Therefore, it cannot weakly contain $pL^2(M)$ because $pM$ is non-amenable.  Therefore,
					\[
					pL^2(M) \prec pL^2(M) \otimes_{M_1} L^2(M)p \implies pL^2(M) \prec pL^2(M)p_1 \otimes_{p_1M_1} p_1L^2(M)p.
					\]
					Since $p_1 \leq p$, we have in turn
					\[
					pL^2(M) \prec pL^2(M)p_1 \otimes_{p_1M_1} p_1L^2(M)p \implies p_1 L^2(M)p_1 \prec p_1 L^2(M)p_1 \otimes_{p_1M_1} p_1L^2(M)p_1,
					\]
					where the latter weak embedding occurs as bimodules over $p_1 M p_1$.  Therefore, by contrapositive, to prove \eqref{eq: non coamenability}, it suffices to show that
					\[
					p_1 L^2(M) p_1 \not \prec p_1 L^2(M)p_1 \otimes_{p_1M_1} p_1L^2(M)p_1
					\]
					as $p_1 M p_1$ bimodules.  By the free compression trick \cite[Lemma 2.2]{UedaTypeIIIfreeproduct}, we have
					\[
					p_1 M p_1 \cong p_1 M_1 * N,
					\]
					where $N$ is non-trivial.  Thus, by replacing $(M_1,M_2,M)$ by $(p_1M_1,N,p_1Mp_1)$, it suffices to prove the claim in the case that $M_1$ is diffuse.
					
					Arguing as in the proof of \cite[Theorem 3.7]{UedaTypeIIIfreeproduct}, we can find a faithful normal state $\psi_1$ on $M_1$ such that there exists a unitary $u\in M_1^{\psi_1}$ that is Haar with respect to the original state: $\varphi_1(u^n)=0$ for $n\in \Z\setminus\{0\}$. Letting $E_1\colon M\to M_1$ be the unique $\varphi$-preserving conditional expectation, set $\psi:=\psi_1\circ E_1$. We will henceforth identify $M$ with its representation on $L^2(M,\psi)$, which we recall from the proof of \cite[Proposition 3.5]{UedaTypeIIIfreeproduct} decomposes as
					\[
					L^2(M,\psi) = L^2(M_1,\psi) \oplus \mathcal{X}_1\oplus \mathcal{X}_2\oplus \mathcal{X}_3 \oplus \mathcal{X}_4,
					\]
					where $\mathcal{X}_1$,  $\mathcal{X}_2$,  $\mathcal{X}_3$, and  $\mathcal{X}_4$ are the closed subspaces densely spanned by alternating products of the form
					\begin{align*}
						(\ker(\varphi_1)\cdot\ker(\varphi_2))^{n+1} \cdot \ker(\psi_1) &\subset \mathcal{X}_1\\
						(\ker(\varphi_1)\cdot \ker(\varphi_2))^{n+1}  &\subset \mathcal{X}_2\\
						(\ker(\varphi_2)\cdot \ker(\varphi_1))^n \cdot \ker(\varphi_2)\cdot \ker(\psi_1) & \subset \mathcal{X}_3\\
						(\ker(\varphi_2)\cdot\ker(\varphi_1))^n \cdot \ker(\varphi_2) & \subset\mathcal{X}_4,
					\end{align*}
					respectively, where $n \geq 0$. k
					
					Now, suppose towards a contradiction that the inclusion is coamenable and let $E'\colon M_1' \to M'$ be a conditional expectation. Acting on $L^2(M,\psi)$, we have that $M_1'= J_\psi \< M, e_{M_1}\> J_\psi$ and of course $M'= J_\psi M J_\psi$. Thus $E:= J_\psi E'( J_\psi \,\cdot\, J_\psi ) J_\psi$ defines a conditional expectation from the basic construction $\< M, e_{M_1}\>$ onto $M$. Set $\mathcal{K}:=L^2(M_1,\psi_1)\oplus \mathcal{X}_1 \oplus \mathcal{X}_2$ and observe that it is reducing for $J_\psi M_1 J_\psi$ and hence the projection $p_\cK$ onto it lies in $(J_\psi M_1 J_\psi)'= \< M, e_{M_1}\>$. Also, $\mathcal{K}^\perp = \mathcal{X}_3 \oplus \mathcal{X}_4$ and from this we see that $(u^n \mathcal{K}^\perp)_{n\in \N }$ defines a sequence of pairwise orthogonal subspaces of $\mathcal{K}$. Hence for all $N\in \N$ we have
					\[
					\sum_{n=1}^N u^n p_{\mathcal{K}^\perp} u^{-n} \leq p_\mathcal{K}.
					\]
					But then since $u$ lies in the centralizer for $\psi$ we have
					\[
					\psi( E[p_{\mathcal{K}^\perp}]) = \frac{1}{N} \sum_{n=1}^N \psi( u^{-n} u^n E[p_{\mathcal{K}^\perp}]) =\frac{1}{N} \sum_{n=1}^N \psi( E[ u^n p_{\mathcal{K}^\perp} u^{-n}]) \leq \frac{1}{N} \psi( E[ p_{\mathcal{K}}]).
					\]
					Letting $N\to \infty$, we see that $\psi( E[p_{\mathcal{K}^\perp}])=0$ and so $E[p_{\mathcal{K}^\perp}]=0$ by the faithfulness of $\psi$.
					
					Next, using that $M_2$ is non-trivial, we can find an invertible element $a\in \ker(\varphi_2)$. Observe that $a \mathcal{K} \subset \mathcal{K}^\perp$. Consequently, one has $ a p_{\mathcal{K}} = p_{\mathcal{K}^\perp} a p_{\mathcal{K}}$. But then
					\[
					a E[ p_\mathcal{K}] a^* = E[ a p_\mathcal{K} a^*] = E[ p_{\mathcal{K}^\perp} a p_{\mathcal{K}} a^* p_{\mathcal{K}^\perp}] \leq \|a p_{\mathcal{K}} a^*\| E[ p_{\mathcal{K}^\perp}] =0.
					\]
					Since $a$ is invertible, this yields $E[ p_{\mathcal{K}}]=0$. But then we have arrived at the contradiction
					\[
					1 = E[1] = E[  p_{\mathcal{K}} +  p_{\mathcal{K}^\perp}] = 0. 
					\]
					Thus the inclusion $M_1\subseteq M$ is not coamenable.
				\end{proof}

				\subsection{Fullness of a corner of the graph product}
				
				\begin{lemma} \label{lem: choose V0 for fullness}
					Let  $(M, \varphi) = \gp_{v\in\cG}(M_v, \varphi_v)$ be a graph product of non-trivial von Neumann algebras over a join-irreducible graph $\cG$ with $|\cV| \geq 3$.
					Assume either that $|\cV| \geq 4$ or that $\dim M_v > 2$ for at least one $v \in \cV$.  Then there exists $\cV_0 \subseteq \cV_1 \subseteq \cV$ such that
					\begin{enumerate}[(1)]
						\item $|\cV_0| = 2$ or $3$.
						\item $\cV_1 := \cV_0 \cup \bigcap_{v \in \cV_0} S(v) \subsetneq \cV$.
						\item There is a central projection $p$ in $M_{\cV_0}$ such that $p M_{\cV_0}$ is a diffuse factor with $(pM_{\cV_0})' \cap (pM_{\cV_0})^\omega = \C p$.
						\item For every $U \subsetneq \cV_0$, we have
						\[
						pL^2(M_{\cV_0}) \not \prec pL^2(M_{\cV_0}) \otimes_{M_U} L^2(M_{\cV_0})p.
						\]
					\end{enumerate}
					Moreover, we can take $|\cV_0| = 2$ unless $\dim M_v = 2$ for all $v$.
				\end{lemma}
				
				\begin{proof}
					\noindent\textbf{Case 1:} Suppose there exists some vertex $v$ with $\dim M_v > 2$.
					Since $\cG$ is irreducible, let $w$ be non-adjacent to $v$.
					Let $\cV_0 = \{v,w\}$.
					Then $\cV_1$ cannot be all of $\cV$ since then $\cG$ would split as the graph join of $\{v,w\}$ with $S(v) \cap S(w)$.
					Let $p$ be the projection onto the diffuse part of $M_{\{v,w\}} = M_v * M_w$.  By Ueda's theorem \cite[Theorem 4.1]{UedaTypeIIIfreeproduct}, $pM_{\{v,w\}}$ is full and $(pM_{\{v,w\}})' \cap (pM_{\{v,w\}})^\omega = \C$.  Moreover, by Proposition \ref{prop: no coamenability in free products},
					\[
					pL^2(M_{\{v,w\}}) \not \prec pL^2(M_{\{v,w\}}) \otimes_{M_v} L^2(M_{\{v,w\}})p
					\]
					and
					\[
					pL^2(M_{\{v,w\}}) \not \prec pL^2(M_{\{v,w\}}) \otimes_{M_w} L^2(M_{\{v,w\}})p.
					\]
					Thus, (4) holds.\\
					
					\noindent \textbf{Case 2:} In the remaining case, $\dim M_v = 2$ for all $v$.  In particular, this implies that $M$ is separable (as well as tracial).  Since $\cG$ is join-irreducible and $|\cV| \geq 3$, there exist vertices $u$, $v$, $w$ such that $v$ and $w$ are not adjacent to $u$.  Let $\cV_0 = \{u,v,w\}$, so that $M_{\cV_0}$ splits as the free product of $M_u$ with $M_{\{v,w\}}$.  Let $p$ be the projection onto the diffuse part of $M_{\cV_0}$, so $pM_{\cV_0}$ is a full factor and satisfies $(pM_{\cV_0})' \cap (pM_{\cV_0})^{\omega} = \C p$.  For any $U \subsetneq \cV_0$ of cardinality $2$, the algebra $M_{\mathcal{W}}$ is generated by two two-dimensional algebras that are either in free or tensor position, so it is amenable; likewise, if $|U| = 1$, then $M_U$ is two-dimensional and in particular amenable.  Thus, $pM_U$ is also amenable, and
					\[
					L^2(pM_{U}) \prec L^2(pM_{U}) \otimes L^2(pM_{U})
					\]
					as bimodules over $p M_{U}$.  Taking the tensor product on both sides with $L^2(pM_{\cV_0})$ over $pM_U$, we see that
					\[
					L^2(pM_{\cV_0}) \otimes_{M_U} L^2(pM_{\cV_0}) \prec L^2(pM_{\cV_0}) \otimes L^2(pM_{\cV_0})
					\]
					as bimodules over $pM_{\cV_0}$.  Since $pM_{\cV_0}$ is not amenable,
					\[
					L^2(pM_{\cV_0}) \not \prec
					L^2(pM_{\cV_0}) \otimes L^2(pM_{\cV_0}),
					\]
					and therefore
					\[
					L^2(pM_{\cV_0}) \not \prec
					L^2(pM_{\cV_0}) \otimes_{M_U} L^2(pM_{\cV_0})
					\]
					Since $|\cV| \geq 4$ by assumption, we have $\cV_0 \neq \cV$.
					Hence, we also have $\cV_1 \subsetneq \cV$ for the same reason as in Case 2.
				\end{proof}
				
				\begin{lemma} \label{lem: first reduction of approximate center}
					Let  $(M, \varphi) = \gp_{v\in\cG}(M_v, \varphi_v)$ be a graph product of non-trivial von Neumann algebras over a join-irreducible graph $\cG$ with $|\cV| \geq 3$.
					Let $\cV_0$, $\cV_1$, and $p$ be as in the previous lemma.
					Then for any free ultrafilter $\omega$ on an index set $I$, we have
					\[
					(pMp)' \cap pM^{\omega}p \subseteq p M_{\cV_1}^{\omega} p.
					\]
				\end{lemma}
				
				\begin{proof}
					By the bimodule decomposition theorem for graph products (Theorem~\ref{thm: bimodule decomposition for graph products 2}), as bimodules over $M_{\cV_0}$, we have
					\[
					L^2(M) \cong L^2(M_{\cV_1}) \oplus \bigoplus_{U \subsetneq \cV_0} (L^2(M_{\cV_0}) \otimes_{M_U} L^2(M_{\cV_0}))^{\oplus r_U}
					\]
					for some numbers $r_U \in \bN_0 \cup \{\infty\}$, and hence
					\[
					pL^2(M)p \cong pL^2(M_{\cV_1}) \oplus \bigoplus_{U \subsetneq \cV_0} (pL^2(M_{\cV_0}) \otimes_{M_U} L^2(M_{\cV_0})p)^{\oplus r_U}.
					\]
					By the lack of weak containment in Lemma~\ref{lem: choose V0 for fullness} item (4), the terms $(pL^2(M_{\cV_0}) \otimes_{M_U} L^2(M_{\cV_0})p)^{\oplus r_U}$ do not weakly contain $p L^2(M_{\cV_0}) p$.
					Since $pM_{\cV_0}$ is a factor and $p L^2(M_{\cV_0}) p$ is not weakly contained in each of the summands $(pL^2(M_{\cV_0}) \otimes_{M_U} L^2(M_{\cV_0})p)^{\oplus r_U}$, it follows that it is not weakly contained in their direct sum (see \cite[Lemma 6.1]{tesseract} and \cite[Theorem 1.5]{FellSpaces}).
					Therefore, by applying Lemma~\ref{lem: bimodules and relative commutants} to $pM_{\cV_0}$, we obtain
					\[
					\cZ(pM^\omega p) \subseteq (pM_{\cV_0})' \cap (pMp)^\omega \subseteq (pM_{\cV_1}p)^\omega. \qedhere
					\]
				\end{proof}
				
				\begin{lemma} \label{lem: pushing the approximate center}
					Let $(M,\varphi)= \gp_{v\in\cG}(M_v, \varphi_v)$ be a graph product of non-trivial von Neumann algebras over a finite graph $\mathcal{G}$.
					Let $\cV_0 \subseteq \cV_1 \subseteq \cV$ and $w \in \cV \setminus \cV_1$.
					Let $p$ be a central projection in $M_{\cV_0}$ such that $(pM_{\cV_0})' \cap (pM_{\cV_0})^\omega = \C p$.
					Suppose that either $E_{M_{S(w)}}(p) = p$ or $E_{M_{S(w)}}(p)$ is invertible.
					Then for any free ultrafilter $\omega$ on $\mathbb{N}$,
					\[
					(pMp)' \cap p M_{\cV_1}^{\omega} p \subseteq p M_{\cV_1 \cap S(w)}^{\omega} p.
					\]
				\end{lemma}
				
				\begin{proof}
					Let $\tilde{\cG}$ and $(\tilde{M},\tilde{\varphi})$ be the graph obtained by adding infinitely many copies of $w$ as in Notation~\ref{not: infinite copies}, and adopt all of Notation~\ref{not: infinite copies}.
					Fix $a \in M_w$ self-adjoint with $\varphi_w(a) = 0$ and $\varphi_w(a^2) = 1$ and let $a_j$ be as in Lemma~\ref{lem: averaging trick}.
					Let $\alpha_j^{\omega}: M_{\cG}^{\omega} \to M_{\tilde{\cG}}^{\omega}$ be the ultrapower of $\alpha_j$, and define $\alpha_0^{\omega}$ similarly.
					Since the conditional expectation is preserved by ultraproducts, we have for $x \in M_{\cV_1}^{\omega}$,
					\[
					\norm*{ \frac{1}{m} \sum_{j=1}^m a_j \alpha_0^{\omega}(x) a_j - \alpha_0^{\omega}(E_{M_{S(w)}}^{\omega}(x)) }_{\tilde{\varphi}^{\omega}} \leq m^{-1/2} \max(\norm{a}_\varphi^2, \norm{a^2}_\varphi) \norm{x}_{\varphi^{\omega}}.
					\]
					Let $z \in (pMp)' \cap \cZ(pM^{\omega} p)$.
					Assume without loss of generality that $z$ is self-adjoint, so $\norm{z}_{\varphi^\omega}^{\sharp} = \sqrt{2} \norm{z}_{\varphi^\omega}$.
					Then as in Lemma~\ref{lem: pushing the center}, we get
					\[
					\frac{1}{m} \sum_{j=1}^m \alpha_0(p)a_j \alpha_0^{\omega}(pzp) a_j \alpha_0(p)  = \alpha_0^{\omega}(z) \frac{1}{m} \sum_{j=1}^m \alpha_0(p)a_j\alpha_0(p)a_j \alpha_0(p),
					\]
					and recalling that $\alpha_0(p)$ is in the centralizer of the state and taking $m \to \infty$,
					\[
					\alpha_0(p) \alpha_0^{\omega}(E_{S(w)}^{\omega}(z)) \alpha_0(p) = \alpha_0^{\omega}(z) \alpha_0(p) \alpha_0(E_{S(w)}(p)) \alpha_0(p),
					\]
					which implies that
					\[
					p E_{M_{S(w)}}^{\omega}(z)p = z p E_{M_{S(w)}}(p) p.
					\]
					The rest of the argument is the same as Lemma~\ref{lem: pushing the center}.
				\end{proof}
				
				\begin{lemma} \label{lem: destroying the approximate center}
					Let  $(M, \varphi) = \gp_{v\in\cG}(M_v, \varphi_v)$ be a graph product of non-trivial von Neumann algebras over a join-irreducible graph $\cG$ with $|\cV| \geq 3$.
					In the case that $\dim M_v = 2$ for all $v$, assume that $|\cV| \geq 4$.
					Let $\cV_0$, $\cV_1$, and $p$ be as in Lemma~\ref{lem: choose V0 for fullness}.
					Then
					\[
					(pMp)' \cap pM^{\omega}p = \C p.
					\]
				\end{lemma}
				
				\begin{proof}
					By Lemma~\ref{lem: first reduction of approximate center}, we have
					$(pMp)' \cap pM^{\omega}p \subseteq pM_{\cV_1}^{\omega} p$. Let $U \subseteq \cV_1 \setminus \cV_0$ be a minimal subset such that $(pMp)' \cap pM^{\omega}p \subseteq pM_U^{\omega}p$.
					The existence of a minimal $U$ is clear since $\cV$ is finite.
					If $U$ is not empty, then there exist $u \in U$ and $w \in \cV \setminus (U \cup \cV_0)$ that are not adjacent.
					We saw in the proof of Lemma~\ref{lem: destroying the center} that $E_{M_{S(w)}}(p)$ is either invertible or equal to $p$ in the case that $|\cV_0| = 2$.
					
					Now consider the case where $\cV_0 = \{v_1,v_2,v_3\}$ with $v_1$ not adjacent to $v_2$ and $v_3$.  Assume without loss of generality that $\dim M_v = 2$ for all $v$.  Let $W = \cV_0 \cap S(w)$.  We then consider several cases:
					\begin{itemize}
						\item If $W = \cV_0$, then $E_{M_W}(p) = p$.
						\item If $W = \{v_1\}$ or $\{v_2,v_3\}$, then $E_{M_W}(p)$ is invertible by Lemma~\ref{lem: expectation invertibility}.
						\item If $W = \{v_2\}$ or $\{v_3\}$, then $E_{M_W}(p) = E_{M_W}(E_{M_{\{v_2,v_3\}}}(p))$ which is invertible since it is the expectation of a positive invertible element.
						\item Suppose that $W = \{v_1,v_2\}$ (and the case of $\{v_1,v_3\}$ is symmetrical).
						If $v_2 \not \sim v_3$, then we again can apply Lemma~\ref{lem: expectation invertibility} as in the case of $W = \{v_2,v_3\}$.
						So suppose that $v_2 \sim v_3$, in which case $M$ is the free product of a two-dimensional and four-dimensional commutative algebra, so the atoms are classified by Ueda's theorem (or even by Dykema's). As noted in Remark~\ref{rem: free product discrete projections}.(2), each minimal central projection in $M_{\cV_0}$ is beneath on of the minimal central projections in $M_W$, and for each of the projections $q$ in $M_W$, the masses of the projections in $M_{\cV_0}$ add up to less than $\varphi(q)$.  Hence, $E_{M_W}(p)$ is invertible by similar reasoning as in Lemma \ref{lem: expectation invertibility}.
					\end{itemize}
					Hence, Lemma~\ref{lem: pushing the approximate center} can be applied to conclude that
					\[
					(pMp)' \cap pM_{\cV_0 \cup U}^{\omega}p \subseteq pM_{(\cV_0 \cup U) \cap S(w)}^\omega p,
					\]
					which contradicts minimality of $U$.  Therefore,
					\[
					(pMp)' \cap pM^{\omega}p \subseteq pM_{\cV_0}^\omega p.
					\]
					But $pM_{\cV_0}$ was chosen to be a diffuse factor with $(pM_{\cV_0})' \cap (pM_{\cV_0})^\omega = \C p$.  Therefore, $pMp$ is a full factor.
				\end{proof}

				\section{Proof of the main results and consequences} \label{sec: proof of main}
				
				\subsection{Proof of Theorem~\ref{introthm: factoriality}}
				
				Let $(M,\varphi)$ be the graph product of non-trivial von Neumann algebras $(M_v,\varphi_v)$ over a finite join-irreducible graph $\cG$ with $|\cV| \geq 3$.\\
				
				\noindent\textbf{(1):} Theorem~\ref{thm: factoriality}.(1) and (2) show that $Q_0 = zM$ is a factor and $(1-z)M$ is finite-dimensional.  Thus, $(1-z)M$ can be decomposed as a direct sum of matrix algebras, i.e.\ finite-dimensional factors, $Q_j$.
				
				It remains to show fullness of $Q_0$.  First, consider the exceptional case that $\dim M_v = 2$ for all $v$ and $|\cV| = 3$.  In this case, to be join-irreducible, $\cG$ must have zero or one edges, and so $M$ splits as a free product of two algebras that are not both two-dimensional.  Thus, the claim about fullness follows directly from Ueda's result. For the remaining, cases the previous lemma showed that $pMp = pQ_0p$ is a full factor satisfying $(pQ_0 p)' \cap (p Q_0 p)^\omega = \C$.  Since the central support of $p$ in $M$ is $z$ by the factoriality of $Q_0$, it follows that that $Q_0' \cap Q_0^\omega = \C$.\\
				
				\noindent\textbf{(2):} Theorem~\ref{thm: factoriality}.(3) shows that the modular period group $\T(Q_0)$ is exactly the set of values where $\sigma_t^{\varphi_v} = \id$ for all $v\in \cV$.  Being a closed subgroup of $\R$, it has to be equal to $\R$, $(2 \pi / |\log \lambda|) \Z$ for some $\lambda \in (0,1)$, or $\{0\}$.  In the first case, $\sigma_t^{\varphi_v}$ is trivial for all $t$, and so $\varphi_v$ must be tracial.  Hence, $(M,\varphi)$ is tracial, so $Q_0$ is a $\mathrm{II}_1$ factor. For the remaining cases, first note that the fullness of $Q_0$ implies it cannot be type $\mathrm{III}_0$ thanks to \cite[Theorem 6.18]{AndoHaag14}. Hence \cite[Theorem 3.4.1]{ConnesTypeIIIclass} tells us that  $\T(Q_0)= (2 \pi / |\log \lambda|) \Z$ for $\lambda \in (0,1)$ and $\T(Q_0)=\{0\}$ correspond to when $Q_0$ is type $\mathrm{III}_\lambda$ and type $\mathrm{III}_1$, respectively.\\
				
				\noindent\textbf{(3):} Refer to \cite{CharJek2026}. $\hfill\square$

				\subsection{Proof of Theorem~\ref{introthm: infinite case}}
				Let $Q_0 = zM$ from Theorem~\ref{thm: factoriality}; the theorem implies that $zM$ is a factor and $(1-z)M$ is amenable.  Since $\cG$ is irreducible, it contains vertices $v_1 \not \sim v_2 \not \sim v_3$, and so it contains $M_{v_2} * M_{\{v_1,v_3\}}$, which is non-amenable by Ueda's theorem.  Thus, $M$ is non-amenable, so $zM$ must be non-amenable. Theorem~\ref{thm: factoriality} also gives us $\T(Q_0)=\T(Q)=\{t\in \R\colon \sigma_t^{\varphi_v} = \id \text{ for all }v\in \cV\}$. In order to determine the type of $Q_0$ as in the proof of Theorem~\ref{introthm: factoriality}.(3), we only need to rule out the possibility that it is of type $\mathrm{III}_0$ (but we can no longer appeal to fullness). Note that the case $\T(Q_0)=\R$ still yields that $Q_0$ is a type $\mathrm{II}_1$ factor, and so we may assume that $\T(Q_0)\neq \R$ and therefore that $Q_0$ is a type $\mathrm{III}$ factor. We will consider two cases.\\

				\noindent\textbf{Case 1:} Suppose there exists $\cV'\subseteq \cV$ with $3\leq |\cV'| < +\infty$ such the subgraph induced by $\cV'$ is join-irreducible and $\T(M_{\cV'}) \neq \{0\}$.
				Let $\cV_0 \subseteq \cV_1 \subseteq \cV'$ be as in Corollary~\ref{cor: creation of V0}, and let $p\in M_{\cV_0}$ be the projection onto the diffuse part of $M_{\cV_0}$.
				Observe that:
				\[
				\T(pM_{\cV_0}) \supseteq \T(M_{\cV_0}) \supseteq \{t\in \R\colon \sigma_t^{\varphi_v}=\id\ \forall v\in \cV_0\} \supseteq \T(M_{\cV'}) \neq \{0\},
				\]
				where the third inclusion follows from Theorem~\ref{thm: factoriality}.
				We claim that $(p M_{\cV_0})^\varphi = p M_{\cV_0}^\varphi$ is diffuse.
				Indeed, assume towards a contradiction that there exists a minimal projection $q\in p M_{\cV_0}^\varphi$.
				Then $q M_{\cV_0} q$ is diffuse but $(q M_{\cV_0} q)^\varphi = q M_{\cV_0}^\varphi q = \C q$.
				This implies that $q M_{\cV_0} q$ is a type $\mathrm{III}_1$ factor by \cite[Theorem 3]{Longo1979} (see also \cite[Lemma 2.1]{MarrakchiVaes2024}), and we therefore have the contradiction:
				\[
				\T(p M_{\cV_0}) \subset \T( q M_{\cV_0} q) = \{0\}.
				\]
				Using that $p M_{\cV_0}^\varphi$ is diffuse and with $\varphi$-expectation in $p M p$, we then have using \cite[Proposition 4.4]{HJKENS2027} that
				\[
				L^2(\cN_{pMp}(p M_{\cV_0}^\varphi)'', \varphi) \subseteq L^2_{\cross}( p M_{\cV_0}^\varphi \subseteq p M p ) \subseteq L^2_{\cross}( p M_{\cV_0} \subseteq p M p) \subseteq L^2( p M_{\cV_1} p, \varphi);
				\]
				here the last inclusion follows from Lemma~\ref{lem: coarse diffuseness} and Theorem~\ref{thm: bimodule decomposition for graph products 2} by the same proof as Lemmas~\ref{lem: corner of center 1} and \ref{lem: corner of center 2}.  It follows that
				\[
				( p(M_{\cV'})^\varphi p)'\cap (p M p) \subseteq ( p M_{\cV_0}^\varphi)' \cap p M p \subseteq p M_{\cV_1} p \subseteq p M_{\cV'} p.
				\]
				Thus we can apply Lemma~\ref{lemma: restricted flow of weights} to the inclusion $p M_{\cV'} p \subseteq p M p$, and since $p M_{\cV'} p$ is not type $\mathrm{III}_0$ by Theorem~\ref{introthm: factoriality} neither is $p M p$.
				Since $\cC_M(p) = z$, we further obtain that $Q_0=zM$ is not type $\mathrm{III}_0$.\\
				
				\noindent\textbf{Case 2:} Suppose that every $\cV'\subseteq \cV$ with $3\leq |\cV'| < +\infty$ such the subgraph induced by $\cV'$ is join-irreducible satisfies $\T(M_{\cV'})=\{0\}$.
				Let $(\cV_i)_{i\in I}$ be an increasing net of finite subsets of $\cV$ with $\bigcup_i \cV_i = \cV$, $|\cV_i|\geq 3$, and such that the subgraph $\cG_i$ induced by each $\cV_i$ is join-irreducible.
				These $\cV_i$ can be found by considering the edge-complement of $\cG$ (which is connected by virtue of $\cG$ being join-irreducible), witnessing it as an inductive limit of connected finite subgraphs, and then taking the edge-complements of these finite subgraphs.
				For each $i\in I$, let $p_i \in M_{\cV_i}$ be the central projection onto the diffuse summand of $M_{\cV_i}$.
				Then Theorem~\ref{thm: factoriality} gives that $p_i M_{\cV_i}$ is a diffuse factor and $(1-p_i) M_{\cV_i}$ is finite dimensional, and thus the inclusion $M_{\cV_i} \subseteq M_{\cV_j}$ for $i\leq j$ implies $p_i \leq p_j$.
				Consequently, fixing any $i_0\in I$ we have that $p_{i_0} M_{\cV_i} p_{i_0}$ is a diffuse factor for all $i\geq i_0$, and our assumption that $\T(M_{\cV_i})=\{0\}$ along with Theorem~\ref{introthm: factoriality} implies $p_{i_0} M_{\cV_i} p_{i_0}$ is of type $\mathrm{III}_1$.
				Since $p_{i_0} M p_{i_0}$ is generated by the increasing net $(p_{i_0} M_{\cV_i} p_{i_0})_{i\in I}$, Lemma~\ref{lemma: generated by III_1 subfactors} implies $p_{i_0} M p_{i_0}$ is type $\mathrm{III}_1$.
				Recalling that $\cC_M(p_{i_0}) = z$, it follows that $Q_0 = z M$ is type $\mathrm{III}_1$. $\hfill\square$

				\subsection{Characterization of factoriality and fullness}
				For completeness, we record the following corollaries characterizing when a graph product over an arbitrary finite graph fails to be a factor, and when a factorial graph product fails to be full.  These generalize the results from \cite[Main Theorem 0.5]{tesseract} which handled the case when each $M_v$ has a state-zero unitary in the centralizer of $\varphi_v$.
				
				\begin{corollary} \label{cor: factoriality classification}
					Let $\cG = (\cV, \cE)$ be a finite graph which is not necessarily join-irreducible.
					Let $(M, \varphi)$ be the graph product over $\cG$ of non-trivial von Neumann algebras $(M_v, \varphi_v)$.
					Then $M$ is not a factor if and only if (at least) one of the following holds:
					\begin{enumerate}
						\item there is $v \in \cV$ so that $\set{v}$ is a join-irreducible component of $\cG$ and $M_v$ is not a factor;
						
						\item there are $v, w \in \cV$ so that $\set{v, w}$ is a join-irreducible component of $\cG$ and $M_v * M_w$ is not a factor (this is classified by \cite[Theorem 4.1]{UedaTypeIIIfreeproduct}); or
						
						\item there is a join-irreducible component $S \subseteq \cV$ with $\abs{S} \geq 3$ so that, letting $\cG'$ be the subgraph induced by $S$, the graph product $\gp_{v \in \cG'} (M_v, \varphi_v)$ has a finite dimensional summand (these are classified by \cite[Theorem B]{CharJek2026}).
					\end{enumerate}
				\end{corollary}
				
				\begin{proof}
					Consider the decomposition of $\cG$ as a graph join of join-irreducible components $(\cG_i)_{i \in I}$ (see \cite[Theorem 1]{JoinDecomposition}).
					This results in a decomposition of $(M,\varphi)$ as the tensor product of $\gp_{v \in \cG_i} (M_v,\varphi_v)$.
					Factoriality of $M$ is equivalent to factoriality of all the tensorands.
					Condition (1) characterizes factoriality for each of the singleton components.
					Condition (2) characterizes factoriality for each of the two-vertex join-irreducible components by \cite[Theorem 4.1]{UedaTypeIIIfreeproduct}.
					Condition (3) characterizes factoriality for each of the join-irreducible components with at least three vertices by Theorem~\ref{introthm: factoriality}.
				\end{proof}
				
				\begin{corollary} \label{cor: full factor classification}
					Let $\cG = (\cV, \cE)$ be a finite graph which is not necessarily join-irreducible.
					Let $(M, \varphi)$ be the graph product over $\cG$ of non-trivial von Neumann algebras $(M_v, \varphi_v)$, and suppose that $M$ is a factor.
					Then $M$ is not full if and only if there is a vertex $v \in \cV$ adjacent to every other vertex of $\cG$ with $M_v$ not full.
				\end{corollary}
				
				\begin{proof}
					Again, we use the join decomposition of the graph product and the resulting tensor product decomposition of the graph product von Neumann algebra.
					Since we have assumed that $M$ is a factor, each of the tensorands must be a factor.
					By \cite[Corollary 2.3]{Connes} and \cite[Corollary B]{HMVUltra}, $M$ is a full factor if and only if all of the tensorands are full factors.
					Now a join-irreducible component of size $2$ corresponds is a free product.
					By Ueda's theorem \cite[Theorem 4.1]{UedaTypeIIIfreeproduct}, if a free product is a factor, it is automatically full.
					Likewise, by Theorem~\ref{introthm: factoriality}, if the algebra associated to a join-irreducible component of size at least $3$ is a factor, it is automatically full.
					Hence, the fullness of the entire tensor product is equivalent to the fullness of all the $M_v$'s associated to the singleton join-irreducible components.
					Finally, note that $\{v\}$ is a singleton component if and only if $v$ is adjacent to all the other vertices in $\cG$.
				\end{proof}
				
				\section{An infinite graph example} \label{sec: infinite graphs}
				
				This section will describe examples of infinite graph products exhibiting behavior which is impossible for finite graphs.  All our examples are based on the same graph.
				
				\begin{proposition} \label{prop: infinite graph example}
					Consider the graph with vertex set $\bN$ such that, for $i < j$, we have $i \sim j$ if and only if $j$ is odd.
					\begin{enumerate}
						\item $\cG$ is join-irreducible.
						\item Given $(M_v,\varphi_v)$ for $v \in \bN$, let $(M,\varphi)$ be the graph product, let $[n] = \{1,\dots,n\}$, and let $M_{[n]}$ be the von Neumann subalgebra generated by $M_1$, \dots, $M_n$ in $M$ and $\varphi_{[n]}$ the state restricted to $M_{[n]}$.  Then
						\[
						(M_{[n+1]},\varphi_{[n+1]}) = \begin{cases}
							(M_{[n]},\varphi_{[n]}) \otimes (M_{n+1},\varphi_{n+1}), & n \text{ even} \\
							(M_{[n]},\varphi_{[n]}) * (M_{n+1},\varphi_{n+1}), & n \text{ odd,}
						\end{cases}
						\]
						and $(M,\varphi)$ is the inductive limit of $(M_{[n]},\varphi_{[n]})$.
						\item For any choice of diffuse $(M_v,\varphi_v)$ for $v \in \bN$, $M$ is a non-amenable, non-full factor.
					\end{enumerate}
				\end{proposition}
				
				\begin{proof}
					\textbf{(1):} To show that $\cG$ is join-irreducible, it suffices to show that the complementary graph is connected.
					Fix two vertices $i$ and $j$ with $i < j$.
					If $j$ is even, then $i \not \sim j$.
					If $j$ is odd, then $i \not \sim j + 1 \not \sim j$.\\
					
					\noindent\textbf{(2):} The fact that $M$ is the inductive limit of $M_{[n]}$ is clear from the definition of graph products.  The expression for $M_{[n+1]}$ in terms of $M_{[n]}$ follows from the behavior of graph products under disjoint unions and graph joins.\\
					
					\noindent\textbf{(3):} Factoriality of $M$ follows from Theorem~\ref{introthm: factoriality}.  It is also non-amenable since it is contains a non-trivial free product.  However, to see that it is not full, let $u_n$ be a Haar unitary in $M_{2n+1}$.  Then $u_n$ commutes with $M_{[2n]}$, and hence the sequence $(u_n)$ is asymptotically central and non-trivial.
				\end{proof}
				
				\begin{example} \label{ex: diffuse amenable part}
					Let $\cG$ be the graph from Proposition~\ref{prop: infinite graph example}.  Fix $k$ and $\ell$ in $\mathbb{N}$.  Fix a state $\psi$ on the matrix algebra $\mathbb{M}_k$ given $\psi(A) = \Tr(AD)$ where $D = \diag(\lambda_1,\dots,\lambda_k)$ with $\lambda_1 \geq \lambda_2 \geq \dots \geq \lambda_k$.  let
					\[
					M_n = (\mathbb{M}_k,\psi)^{\oplus \ell} \text{ for } n \text{ odd,}
					\]
					where the direct summands have equal weight $1/\ell$.  Moreover, let
					\[
					M_n = \underset{\alpha_n}{\C} \oplus \underset{1-\alpha_n}{\C} \text{ for } n \text{ even,}
					\]
					where $\alpha_n \geq 1/2$.  We claim that
					\begin{equation} \label{eq: infinite graph example computation}
						M_{[2n-1]} = \underset{\beta_n}{((\mathbb{M}_k,\psi)^{\oplus \ell})^{\otimes n}} \oplus \underset{1-\beta_n}{Q_n}
					\end{equation}
					where $Q_n$ is a diffuse and $\beta_n$ is some weight in $[0,1)$, and moreover, for some choices of $\alpha_n$, we can arrange that $\beta_n$ is non-zero.
					The base case $n = 1$ of \eqref{eq: infinite graph example computation} is immediate by definition of $M_1$.
					Now suppose the claim holds for $M_{[2n-1]}$.
					Here note that
					\[
					((\mathbb{M}_k,\psi)^{\oplus \ell})^{\otimes n} = ((\mathbb{M}_k,\psi)^{\otimes n})^{\oplus \ell^n},
					\]
					and if this term has overall weight $\beta_n$, then each of the factor summands has weight $\ell^{-n} \beta_n$.  By Ueda's theorem \cite[Theorem 4.1]{UedaTypeIIIfreeproduct}, the free product $M_{[2n]}$ has the form
					\[
					M_{[2n-1]} = \underset{\beta_{n+1}}{((\mathbb{M}_k,\psi)^{\otimes n})^{\oplus \ell^n}} \oplus \underset{1-\beta_{n+1}}{\tilde{Q}_n},
					\]
					where $\beta_n > 0$ precisely when
					\[
					\frac{\ell^n}{\beta_n} \left( \sum_{j=1}^k \frac{1}{\lambda_j} \right)^n < \frac{1}{1 - \alpha_n},
					\]
					and in this case each summand $(\mathbb{M}_k,\psi)^{\otimes n}$ has weight
					\[
					\frac{\beta_n}{\ell^n} \left( 1 - (1 - \alpha_n) \frac{\ell^n}{\beta_n} \left( \sum_{j=1}^k \frac{1}{\lambda_j} \right)^n \right).
					\]
					Thus,
					\begin{equation} \label{eq: formula for beta n}
						\beta_{n+1} = \beta_n \left( 1 - (1 - \alpha_n) \frac{\ell^n}{\beta_n} \left( \sum_{j=1}^k \frac{1}{\lambda_j} \right)^n \right).
					\end{equation}
					Then upon taking the tensor product with $M_{2n+1}$, we have
					\[
					M_{[2n+1]} = \underset{\beta_{n+1}}{((\mathbb{M}_k,\psi)^{\oplus \ell})^{\otimes (n+1)}} \oplus \underset{1-\beta_{n+1}}{Q_{n+1}},
					\]
					where $Q_{n+1} = \tilde{Q}_n \otimes (\mathbb{M}_k,\psi)^{\oplus \ell}$.
					
					For each $n$, by taking $1 - \alpha_n$ arbitrarily close to zero, we can arrange that $\beta_{n+1}$ takes any value in $[0,\beta_n)$.  In particular, appropriate choices of $(\alpha_n)_{n \in \N}$ will guarantee that
					\[
					\beta = \lim_{n \to \infty} \beta_n = \inf_n \beta_n > 0,
					\]
					and in fact, it can take any value in $[0,1)$.  In this case, we see that the inductive limit has a summand of the form
					\[
					((\mathbb{M}_k,\psi)^{\oplus \ell})^{\otimes \infty} \cong \begin{cases} L^\infty[0,1] \overline{\otimes} (\mathbb{M}_k,\psi)^{\otimes \infty}, & \ell > 1, \\
						(\mathbb{M}_k,\psi)^{\otimes \infty}, & \ell = 1.
					\end{cases}
					\]
					Indeed, $M$ is formed by an inductive limit from the inclusion maps
					\[
					M_{[2n-1]} = \underset{\beta_n}{((\mathbb{M}_k,\psi)^{\oplus \ell})^{\otimes n}} \oplus \underset{1-\beta_n}{Q_n} \to M_{[2n-1]} = \underset{\beta_{n+1}}{((\mathbb{M}_k,\psi)^{\oplus \ell})^{\otimes (n+1)}} \oplus \underset{1-\beta_{n+1}}{Q_{n+1}},
					\]
					and if we restrict the domain and codomain to the atomic part, the restricted map is simply the tensor inclusion
					\[
					((\mathbb{M}_k,\psi)^{\oplus \ell})^{\otimes n} \to ((\mathbb{M}_k,\psi)^{\oplus \ell})^{\otimes (n+1)}.
					\]
					Thus, by tracking the images in the atomic parts along the inductive limit, we see that we obtain an infinite tensor product of these terms with weight $\beta$.
					Meanwhile, the complementary summand in $M$ of weight $1 - \beta$ is $zM$ where $z$ is the union of the projections onto the diffuse parts of $M_{[2n]}$.
					In particular, $zM$ contains the diffuse part of any of the two-fold free products, so it agrees with the diffuse factor in Theorem~\ref{thm: factoriality}.
					Therefore, by choosing various $\ell$, $k$, and $\psi$, we see that the amenable part of the infinite graph product can take the following values:
					\begin{itemize}
						\item $L^\infty[0,1]$;
						\item the hyperfinite $\mathrm{II}_1$ factor $\mathcal{R}$;
						\item the Powers hyperfinite $\mathrm{III}_\lambda$ factor $\mathcal{R}_\lambda$ for $\lambda \in (0,1)$;
						\item $L^\infty[0,1] \overline{\otimes} \mathcal{R}$;
						\item $L^\infty[0,1] \overline{\otimes} \mathcal{R}_\lambda$.
					\end{itemize}
					We can also suitably modify the construction so that the finite-dimensional algebras tensored at the odd steps $2n+1$ depend on $n$.  This allows us to achieve an arbitrary countable tensor product of finite-dimensional algebras as the amenable summand.  In particular, we can produce a hyperfinite $\mathrm{III}_0$ or $\mathrm{III}_1$ factor, or a finite sum of several of the same factor.
				\end{example}

				\bibliographystyle{plain}
				\bibliography{graph-product}

			\end{document}